\documentclass[11pt]{amsart}

\usepackage[a4paper,margin=1.02in]{geometry}
\usepackage[T1]{fontenc}
\usepackage[utf8]{inputenc}
\usepackage{lmodern}
\usepackage{microtype}
\usepackage{amsmath,amssymb,amsthm,mathtools}
\mathtoolsset{showonlyrefs}
\usepackage{aliascnt}
\usepackage{enumitem}
\usepackage{xcolor}
\usepackage{graphicx}
\usepackage[font=small]{caption}
\usepackage{float}
\usepackage{hyperref}
\usepackage[nameinlink,noabbrev]{cleveref}
\usepackage{orcidlink}

\makeatletter
\let\originalMTnewlabel\MT@newlabel
\renewcommand*\MT@newlabel[1]{\originalMTnewlabel{#1}\originalMTnewlabel{{#1}}}
\makeatother

\newcommand{\dd}{\,\mathrm{d}}
\newcommand{\e}{\mathrm e}
\newcommand{\iu}{\mathrm{i}}

\hypersetup{colorlinks=true,linkcolor=blue!45!black,citecolor=blue!45!black,urlcolor=blue!45!black,pdftitle={On Mallat's Conjecture for Path Continuity in Nonwindowed Wavelet Scattering}}
\setlist{nosep,leftmargin=2em}
\allowdisplaybreaks
\numberwithin{equation}{section}

\newtheorem{theorem}{Theorem}[section]
\newaliascnt{proposition}{theorem}
\newtheorem{proposition}[proposition]{Proposition}
\aliascntresetthe{proposition}
\newaliascnt{lemma}{theorem}
\newtheorem{lemma}[lemma]{Lemma}
\aliascntresetthe{lemma}
\newaliascnt{corollary}{theorem}
\newtheorem{corollary}[corollary]{Corollary}
\aliascntresetthe{corollary}
\theoremstyle{definition}
\newaliascnt{assumption}{theorem}
\newtheorem{assumption}[assumption]{Assumption}
\aliascntresetthe{assumption}
\theoremstyle{remark}
\newaliascnt{remark}{theorem}
\newtheorem{remark}[remark]{Remark}
\aliascntresetthe{remark}
\crefname{theorem}{Theorem}{Theorems}
\crefname{proposition}{Proposition}{Propositions}
\crefname{lemma}{Lemma}{Lemmas}
\crefname{corollary}{Corollary}{Corollaries}
\crefname{remark}{Remark}{Remarks}
\crefname{assumption}{Assumption}{Assumptions}
\crefname{figure}{Figure}{Figures}
\crefname{equation}{}{}
\crefname{appendix}{Appendix}{Appendices}
\Crefname{appendix}{Appendix}{Appendices}
\crefname{section}{Section}{Sections}
\crefname{subsection}{Section}{Sections}
\theoremstyle{plain}
\newtheorem*{mallatconjecture}{Conjecture \textnormal{(\cite[Conjecture 3.8]{Mallat2012}, continuity clause, real inputs, $d=1$)}}
\theoremstyle{definition}
\newtheorem{taggedassumptionx}{Assumption}
\newenvironment{taggedassumption}[1]
  {\renewcommand\thetaggedassumptionx{#1}\taggedassumptionx}
  {\endtaggedassumptionx}
\crefname{taggedassumptionx}{Assumption}{Assumptions}

\newcommand{\N}{\mathbb{N}}
\newcommand{\Nzero}{\mathbb{N}_0}
\newcommand{\Z}{\mathbb{Z}}
\newcommand{\R}{\mathbb{R}}
\newcommand{\C}{\mathbb{C}}
\newcommand{\K}{\mathbb{K}}
\newcommand{\wh}{\widehat}
\newcommand{\one}{\mathbf 1}
\newcommand{\sgn}{\operatorname{sgn}}

\newcommand{\emptyword}{\varnothing}
\newcommand{\Rea}{\operatorname{Re}}
\newcommand{\Ima}{\operatorname{Im}}
\newcommand{\Rise}{\mathcal R}
\newcommand{\Sbar}{\overline{S}}
\newcommand{\Pcal}{\overline{\mathcal P}_\infty}

\title[On Mallat's Conjecture for Path Continuity]{On Mallat's Conjecture for Path Continuity in Nonwindowed Wavelet Scattering}
\author[Max Getter]{%
Max Getter\textsuperscript{$\dagger$}\,
\orcidlink{0009-0001-1269-4623}%
}

\author[S. Ivan Trapasso]{%
S. Ivan Trapasso\textsuperscript{$\ddagger$}\,
\orcidlink{0000-0003-1707-8966}%
}

\begin{document}

\begingroup
\renewcommand{\thefootnote}{\fnsymbol{footnote}}
\footnotetext[2]{%
Chair for Geometry and Analysis, RWTH Aachen University, D-52062 Aachen, Germany; \\ E-mail: \href{mailto:getter@mathga.rwth-aachen.de}{\texttt{getter@mathga.rwth-aachen.de}} (Corresponding author).%
}
\footnotetext[3]{%
Department of Mathematical Sciences ``G.\ L.\ Lagrange'', Politecnico di Torino, Turin, Italy; \\ E-mail: \href{mailto:salvatoreivan.trapasso@polito.it}{\texttt{salvatoreivan.trapasso@polito.it}}.%
}
\endgroup

\begin{abstract}
Mallat conjectured that, under suitable admissibility assumptions, the completed nonwindowed scattering transform is continuous in the Dirac scattering metric for every integrable input. We show that, for every tight one-dimensional analytic wavelet pair whose mother wavelet belongs to $W^{2,1}(\R)$, has finite second absolute moment, and has a real-valued positive-frequency Fourier profile nonzero almost everywhere, continuity at the empty path already fails along paths of length two for a dense $G_\delta$ set of real inputs. The mechanism depends on simple real zeros: without them, depth-two coefficients are generically unbounded near the empty path, whereas with one they are uniformly bounded but generically fail to converge to the value at the empty path along a suitable sequence of paths. We also establish a frequency-rise dichotomy for depth-two paths whose first frequency tends to zero: bounded ratios of second to first frequencies yield convergence for every integrable input, while unbounded ratios yield generic unboundedness when, in addition, the wavelet modulus belongs to $W^{2,1}(\R)$. Both zero regimes occur for tight pairs. Finally, we construct a tight pair whose wavelet has no real zeros and satisfies Mallat's quantitative admissibility condition. For this pair the windowed scattering transform preserves the $L^2$ norm of real inputs, and the generic unboundedness of the depth-two coefficients disproves the continuity clause in Mallat's original admissible setting.
\end{abstract}

\maketitle

\section{Introduction}
\label{sec:introduction}

Mallat's wavelet scattering \cite{Mallat2012} provides a nonlinear representation of a signal by iteratively applying wavelet convolutions and pointwise moduli, with each cascade indexed by a sequence of frequencies called a \emph{path}. The \emph{nonwindowed} scattering transform assigns a numerical coefficient to every finite path, namely the integral of the corresponding scattering response, normalized against the response to a Dirac mass.

Mallat introduced a complete space of finite and infinite scattering paths, equipped with a metric defined through windowed coefficients, and conjectured, in analogy with the continuity of the Fourier transform of an integrable function, that the completed transform is continuous in the path variable for every integrable input \cite[Conjecture 3.8]{Mallat2012}. We show that, for every tight pair in the regularity class considered below, there is a sequence of depth-two paths approaching the empty path along which the coefficients fail to converge to the value at the empty path for a dense $G_\delta$ set of real integrable inputs. At depth two, a simple real zero of the wavelet separates coefficients that remain bounded but fail to converge to the value at the empty path from generically unbounded coefficients. We identify the ratio of the second frequency to the first as the parameter governing the latter behavior and construct a tight pair whose wavelet has no real zeros and satisfies Mallat's quantitative admissibility condition. This places the unboundedness counterexample within the original setting of the conjecture. The resulting counterexample disproves the continuity clause of Mallat's conjecture in dimension one under his original admissibility assumptions. The universal discontinuity theorem applies to every pair satisfying Mallat's one-dimensional assumptions whose mother wavelet is analytic and has the slightly stronger decay specified in \cref{cor:mallat-setting}, and also to Mallat's own Battle-Lemari\'e wavelet \cite{Battle1987,Lemarie1988}, for which his admissibility condition (\cref{ass:admissibility}) has only been checked numerically (\cref{sec:further}). We first recall the path-space framework needed to state the results, referring to \cite{Bruna2013,Bruna2022} for broader background.

\subsection{The completed transform and Mallat's conjecture}

Recall that an analytic wavelet is a nonzero function $\psi\in L^1(\R)$ whose Fourier transform vanishes on $(-\infty,0]$. Following Mallat \cite{Mallat2012}, we also assume that the Fourier transform $\wh\psi$ of the mother wavelet is real-valued.

A \emph{path} is a finite sequence $p=(\lambda_1,\ldots,\lambda_m)$ with entries in the dyadic set $\Lambda\coloneqq\{2^j:j\in\Z\}$. For $\lambda>0$, let $\psi_\lambda(t)\coloneqq\lambda\psi(\lambda t)$ denote the corresponding dilate of the mother wavelet. The scattering propagator is defined recursively on $L^1(\R)\cup L^2(\R)$ by
\begin{equation*}
    U[\emptyword]f=f,\qquad U[\lambda]f=|f*\psi_\lambda|,\qquad U[(\lambda_1,\ldots,\lambda_m)]f=U[\lambda_m]\cdots U[\lambda_1]f,
\end{equation*}
where the empty path $\emptyword$ corresponds to performing no operation.

The nonwindowed scattering coefficient of an integrable input $f$ at a finite path $p$ is
\begin{equation}\label{eq:S-def}
    Sf(p)\coloneqq\frac{\int_\R U[p]f(t)\dd t}{\int_\R U[p]\delta(t)\dd t};
\end{equation}
here $\delta$ denotes the Dirac mass at the origin. For a nonempty path, $U[p]\delta$ is defined by taking $U[\lambda]\delta=|\psi_\lambda|$ in the first layer, and $U[\emptyword]\delta=\delta$ has total mass one. The coefficient is defined whenever the Dirac normalizer in the denominator is nonzero (see \cite[(2.16)]{Mallat2012}). We also use \eqref{eq:S-def} for sequences of length one or two with arbitrary positive frequencies; these sequences belong to Mallat's path space precisely when all frequencies are dyadic.

We also recall the notion of \emph{windowed} scattering transform, obtained by fixing a resolution $J\in\Z$ and retaining only frequencies in $\Lambda_J\coloneqq\{\lambda\in\Lambda:\lambda>2^{-J}\}$. More precisely, given a low-pass filter $\chi$, we set
\[ \chi_J(t)\coloneqq 2^{-J}\chi(2^{-J}t), \]
and define the windowed scattering coefficient\footnote{Here the term \textit{coefficient} refers to a function of the spatial variable.} at any finite path $p$ by
\[S_{\chi_J}[p]f\coloneqq U[p]f*\chi_J.\]
At resolution $J$, the windowed transform retains the coefficients indexed by
\begin{equation*}
    \Lambda_J^*\coloneqq\bigcup_{m\geq0}\Lambda_J^m,\qquad \Lambda_J^0\coloneqq\{\emptyword\}.
\end{equation*}
The relation between the mother wavelet $\psi$ and the low-pass filter $\chi$ is expressed through the \emph{positive-frequency profile} $h\coloneqq\wh\psi|_{(0,\infty)}$ of $\psi$, whose extension by zero to $\R$ we denote by $h\one_{(0,\infty)}$. The pair $(\psi,\chi)$ is said to be \emph{tight} if
\begin{equation}\label{eq:LP}
    \frac12\sum_{j\in\Z}|h(2^{-j}\xi)|^2 =1 \quad (\xi>0), \qquad |\wh\chi(\xi)|^2 =\frac12\sum_{j=-\infty}^{0}|h(2^{-j}|\xi|)|^2,\quad (\xi\neq0).
\end{equation}

Heuristically, the nonwindowed transform is recovered from the windowed one as $J\to\infty$. To this aim, consider the following extension of the set of finite paths:
\begin{equation*}
    \Pcal\coloneqq\{\emptyword\}\cup\Lambda^{\N}\cup\bigcup_{m\geq1}\Lambda^m.
\end{equation*}
We work below with this positive-frequency path space, whereas for complex inputs Mallat also includes the paths obtained by reversing the sign of the first frequency \cite[Section 3.1]{Mallat2012}. Denote by $+$ the concatenation of a finite path with another finite or infinite path; for each finite path $p$ and each resolution $J\in\Z$, the \emph{frequency cylinder} is
\begin{equation*}
    C_J(p)\coloneqq\{p\}\cup\{p+(\lambda)+p':\lambda\in\Lambda,\ \lambda\leq2^{-J},\ p'\in\Pcal\}.
\end{equation*}
Suppose now that $(\psi,\chi)$ is tight, $\chi\in L^2(\R)$, and $h\neq0$ almost everywhere on $(0,\infty)$. The Dirac scattering mass of $C_J(p)$ is $\|S_{\chi_J}[p]\delta\|_{L^2}^2$, and by \cite[Propositions 3.1 and 3.2]{Mallat2012} the infimum of the masses of the cylinders containing two distinct paths $q,q'$ defines a complete metric on $\Pcal$, with $d(q,q)=0$ and
\begin{equation}\label{eq:path-distance}
    d(q,q')\coloneqq\inf\big\{\|S_{\chi_J}[p]\delta\|_{L^2}^2:J\in\Z,\ p\text{ finite},\ q,q'\in C_J(p)\big\}.
\end{equation}

At fixed $J$, the cylinders $C_J(p)$ with $p\in\Lambda_J^*$ are pairwise disjoint and cover all finite paths as well as those infinite paths with at least one frequency at most $2^{-J}$. Mallat's normalization \cite[(3.6) and p.~1358]{Mallat2012} defines, for $f\in L^1(\R)$,
\begin{equation}\label{eq:completed-transform}
    \begin{gathered}
        \Sbar_Jf(q)\coloneqq\sum_{p\in\Lambda_J^*}\frac{\|S_{\chi_J}[p]f\|_{L^2}}{\|S_{\chi_J}[p]\delta\|_{L^2}}\one_{C_J(p)}(q),\\
        \Sbar f(q)\coloneqq\liminf_{J\to\infty}\Sbar_Jf(q),\qquad q\in\Pcal.
    \end{gathered}
\end{equation}
The sum vanishes on the infinite paths outside these cylinders.

Mallat's conjecture, formulated in arbitrary dimension $d$ and for complex inputs, has two clauses, one on continuity and one on exceptional sets of paths (see \cref{rem:exceptional-set} for the latter). We state the continuity clause for real inputs in dimension one:

\begin{mallatconjecture}
    For every real $f\in L^1(\R)$, the completed transform $\Sbar f$ is continuous on $\Pcal$ with respect to the Dirac scattering metric.
\end{mallatconjecture}

Related work on wavelet scattering networks concerns energy propagation \cite{Waldspurger2017,WiatowskiGrohsBolcskei2018,FuehrGetter2025} and stability under deformations \cite{Mallat2012,NicolaTrapasso2023,GetterTrapasso2026}. Chua, Hirn and Little studied well-posedness and deformation stability for finite-depth nonwindowed scattering transforms defined through $L^q$ norms of wavelet-modulus cascades \cite{ChuaHirnLittle2024}. These results address energy propagation across scattering layers or stability with respect to the input, whereas our question concerns continuity in the path variable.

\subsection{The empty path and the frequency-rise ratio}
\label{subsec:empty-path}

\begin{figure}[htbp]
    \centering
    \includegraphics{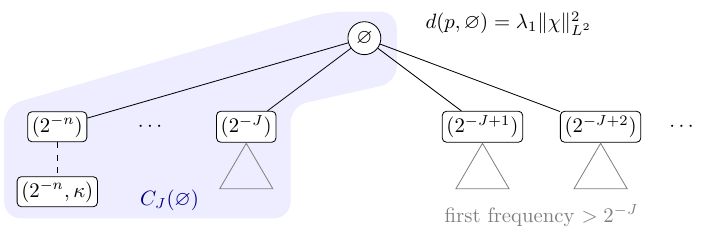}
    \caption{The completed path space near the empty path. The cylinder $C_J(\emptyword)$ (shaded) contains $\emptyword$ together with the full subtrees below every first frequency $\lambda_1\leq2^{-J}$, so that the distance of a nonempty path $p=(\lambda_1,\ldots)$ from $\emptyword$ depends on $\lambda_1$ only. In particular, the depth-two paths $(2^{-n},\kappa)$ converge to $\emptyword$ for every fixed $\kappa\in\Lambda$, although their frequency-rise ratio $\kappa2^n$ is unbounded.}
    \label{fig:tree}
\end{figure}

Since the only cylinders containing $\emptyword$ are the $C_J(\emptyword)$, each of which contains every path whose first frequency is at most $2^{-J}$ regardless of the subsequent frequencies, the distance of a nonempty finite path $p=(\lambda_1,\ldots,\lambda_m)$ from $\emptyword$ is determined by its first frequency alone, as illustrated in \cref{fig:tree}. For such a path $p$, \cref{lem:root-value} yields
\begin{equation*}
    d(p,\emptyword)=\lambda_1\|\chi\|_{L^2}^2,\qquad \Sbar f(p)=Sf(p),\qquad \Sbar f(\emptyword)=\left|\int_\R f\right|.
\end{equation*}
Continuity of $\Sbar f$ at $\emptyword$ along finite paths therefore amounts to the convergence $Sf(p_n)\to|\int_\R f|$ for every sequence $(p_n)_{n\in\N}$ of nonempty finite paths whose first frequency tends to zero. 

On the full path space, the pointwise definition \eqref{eq:completed-transform} already yields a failure of continuity along infinite paths. Indeed, consider $q_n\coloneqq(2^{-n},2^{-n},\ldots)\in\Lambda^\N$. For $J>n$ every entry of $q_n$ exceeds $2^{-J}$, so $q_n$ lies outside all cylinders indexed by $\Lambda_J^*$ and $\Sbar_Jf(q_n)=0$. The distance formula in \cref{lem:root-value} therefore yields
\begin{equation*}
    \Sbar f(q_n)=0,\qquad d(q_n,\emptyword)=2^{-n}\|\chi\|_{L^2}^2\longrightarrow0.
\end{equation*}
Thus $\Sbar f$ is discontinuous at the empty path whenever $\int_\R f\neq0$. For the coefficients on nonempty finite paths, the depth-one limit already forces $|\int_\R f|$ as the only possible value of a continuous extension to the empty path (see \cref{subsec:scale-reduction}). A failure of this limit at depth two therefore precludes every such extension, regardless of the values assigned on infinite paths.

Bruna proved in \cite[Theorem 2.5.1]{Bruna2013} that, for $f\in L^1(\R)$ and every nonempty finite base path $p$, the coefficients $Sf(q)$ converge to $Sf(p)$ as $q\to p$ along finite paths of uniformly bounded order (that is, length) and slope\footnote{At the empty path the signed integral in Bruna's formulation requires a modulus for general real inputs (see \cref{rem:root}).}. In Bruna's notation, $\lambda_k$ is a spatial dilation parameter, so the corresponding central frequency is proportional to $\nu_k=|\lambda_k|^{-1}$, and for a path of length $m\geq2$ the slope is given by
\begin{equation*}
    \max_{1\leq k<k'\leq m}\frac{|\lambda_k|}{|\lambda_{k'}|}=\max_{1\leq k<k'\leq m}\frac{\nu_{k'}}{\nu_k}.
\end{equation*}
For a path $p=(\nu_1,\ldots,\nu_m)$ of length $m\geq2$, we accordingly define its \emph{frequency-rise ratio} by
\begin{equation}\label{eq:rise}
    \Rise(p)\coloneqq\max_{1\leq k<k'\leq m}\frac{\nu_{k'}}{\nu_k}
\end{equation}
and set $\Rise(p)\coloneqq1$ when $m\leq1$.

At depth two bounded slope amounts to boundedness of $\Rise((\varepsilon,\kappa))=\kappa/\varepsilon$, whereas the metric near the empty path allows unbounded rise: for every fixed dyadic $\kappa$, the depth-two paths $(2^{-n},\kappa)$ converge to $\emptyword$, although $\Rise((2^{-n},\kappa))=\kappa2^n$ is unbounded. To make this dependence explicit, write $D_sg(t)\coloneqq s^{-1}g(t/s)$ for $s>0$. For $f\in L^1(\R)$ and $\varepsilon,\kappa>0$, a change of variables with $s=\varepsilon/\kappa$ yields the identity of \cref{lem:scale-covariance},
\begin{equation}\label{eq:heuristic}
    Sf((\varepsilon,\kappa))=\frac{\Phi_s(D_\varepsilon f*\psi)}{\Phi_s(\psi)},\qquad \Phi_s(g)\coloneqq\||g|*D_s\psi\|_{L^1}.
\end{equation}
The functional $\Phi_s$ is defined on $L^1(\R)$, and the quotient is well defined whenever $\Phi_s(\psi)>0$. The Dirac normalizer therefore depends on the path only through the relative scale $s=1/\Rise((\varepsilon,\kappa))$, which stays away from zero precisely when the frequency rise is bounded.

\subsection{The frequency-rise dichotomy}\label{subsec:main}

Let us now list the conditions on the wavelet that will be called into play.

\begin{assumption}[Wavelet conditions]\label{ass:wavelet}
    Let $\psi\in L^1(\R)$ be an analytic wavelet with real-valued Fourier transform and positive-frequency profile $h$. We consider the following conditions:
    \begin{enumerate}
        \item[\textnormal{(N)}] Nondegeneracy: $h\neq0$ almost everywhere on $(0,\infty)$.
        \item[\textnormal{(M)}] Finite second moment: $\int_\R(1+t^2)|\psi(t)|\dd t<\infty$.
        \item[\textnormal{(R)}] Regular modulus: $|\psi|\in W^{2,1}(\R)$.
    \end{enumerate}
\end{assumption}

Our first main result can be viewed as a frequency-rise dichotomy. For the bounded case, we follow Bruna's argument \cite[Section 2.5]{Bruna2013} at depth two, carrying it out for arbitrary positive scales; that argument actually leaves open the cases of unbounded length and slope, and we address the latter for paths of length two whose first frequency tends to zero.

\begin{theorem}[Frequency-rise dichotomy]\label{thm:bruna-iff}
    Let $\psi\in L^1(\R)$ be an analytic wavelet with real-valued Fourier transform, and assume \textnormal{(N)}. Let $(\varepsilon_n)_{n\in\N}$ and $(\kappa_n)_{n\in\N}$ be sequences of positive numbers with $\varepsilon_n\to0$.
    \begin{enumerate}[label=\textnormal{(\roman*)}]
        \item If $\sup_{n\in\N}\frac{\kappa_n}{\varepsilon_n}<\infty$ then, for every $f\in L^1(\R)$,
        \begin{equation*}
            \lim_{n\to\infty}Sf((\varepsilon_n,\kappa_n))=\left|\int_\R f(t)\dd t\right|.
        \end{equation*}
        \item Assume in addition that $\psi$ satisfies \textnormal{(M)} and \textnormal{(R)}. If $\sup_{n\in\N}\frac{\kappa_n}{\varepsilon_n}=\infty$ then, for each $\K\in\{\R,\C\}$, the set of $f\in L^1(\R;\K)$ satisfying
        \[ \limsup_{n\to\infty}Sf((\varepsilon_n,\kappa_n))=\infty \]
        is a dense $G_\delta$ set in $L^1(\R;\K)$.
    \end{enumerate}
\end{theorem}

The theorem applies, for instance, to the classical Cauchy wavelets \cite[Section 2.2]{Waldspurger2017Survey}. Indeed, for an integer $m\geq4$, Fourier inversion of $\wh\psi(\xi)=\xi^{m-1}\e^{-\xi}\one_{(0,\infty)}(\xi)$ yields
\begin{equation*}
    \psi(t)=(m-1)!(1-2\pi\iu t)^{-m},\qquad |\psi(t)|=(m-1)!(1+4\pi^2t^2)^{-m/2}.
\end{equation*}
Since $\wh\psi$ is positive on $(0,\infty)$ we see that (N) holds, and the explicit formula for $|\psi|$ yields (M) and (R) by its decay of order $m\geq4$ and the integrability of its first two derivatives.

Under the wavelet assumptions of part (ii), boundedness of $\kappa_n/\varepsilon_n$ is therefore necessary and sufficient for convergence to $|\int_\R f|$ for every real integrable input. For each sequence with unbounded rise, the coefficients are therefore unbounded on a residual set of inputs; although this set may depend on the sequence, countably many sequences can be handled at once, whereas for each fixed input there is a sequence with unbounded rise along which the coefficients converge to $|\int_\R f|$ (\cref{rem:input-dependent}).

For a tight pair $(\psi,\chi)$ with $\chi\in L^2(\R)$, the completed transform coincides with the nonwindowed coefficients on nonempty finite paths (\cref{subsec:empty-path}), so the unboundedness in \cref{thm:bruna-iff}(ii) carries over to the completed transform near the empty path.

\begin{corollary}[Unboundedness near the empty path]\label{cor:local-unbounded}
    Let $\psi$ satisfy the wavelet assumptions of \cref{thm:bruna-iff}(ii), and let $\chi\in L^2(\R)$ be such that $(\psi,\chi)$ is tight. There is a dense $G_\delta$ set $\mathcal G\subset L^1(\R;\R)$ such that $\Sbar f$ is unbounded on every neighborhood of $\emptyword$ in $\Pcal$ for every $f\in\mathcal G$. Moreover, $\mathcal G\cap W^{\infty,1}_+(\R)$ is a dense $G_\delta$ in the cone $W^{\infty,1}_+(\R)$ of nonnegative functions in $W^{\infty,1}(\R)$, endowed with the relative topology induced by the norms $\|\cdot\|_{W^{r,1}}$, $r\in\Nzero$. In particular, $\Sbar f$ is discontinuous at $\emptyword$ for every $f\in\mathcal G$.
\end{corollary}

\subsection{The role of the wavelet modulus}\label{subsec:modulus}

The assumptions of \cref{thm:bruna-iff} play different roles in the preceding results. Part (i) requires neither (M) nor (R), whereas Mallat's nondegeneracy condition (N) ensures that all Dirac normalizers are positive and that, for tight pairs, \eqref{eq:path-distance} defines a metric. Under (M), the moments of $\psi$ of orders zero, one, and two vanish, and its second primitive
\begin{equation*}
    Q(t)\coloneqq\int_{-\infty}^t(t-u)\psi(u)\dd u,\qquad t\in\R,
\end{equation*}
belongs to $L^1(\R)$ and satisfies $Q''=\psi$ (\cref{lem:automatic-moments,lem:numerator-upper}). Both properties enter the small-scale estimates, but the proofs use only an integrable second primitive of $\psi$, implying that (M) can be replaced by the existence of some $Q\in L^1(\R)$ with $Q''=\psi$ (\cref{rem:primitive}). It is unclear to us whether this condition can be weakened further.

On the other hand, the following result shows that (R) cannot be dropped from part (ii), since a simple real zero of $\psi$ produces a corner in its modulus and leads to a uniform bound on all depth-two coefficients. This is illustrated by the wavelet $\psi_m$ with $\wh{\psi_m}(\xi)\coloneqq\xi^{m-1}(\xi-m)\e^{-\xi}\one_{(0,\infty)}(\xi)$ for an integer $m\geq4$, which has a single simple real zero, at the origin, with $|\psi_m'(0)|=2\pi\,m!$ (\cref{rem:explicit-zero}). Throughout, zeros of a wavelet in $W^{2,1}(\R)$ refer to its continuously differentiable representative.

\begin{proposition}[A simple real zero bounds all depth-two coefficients]\label{prop:zero-cap}
    Let $\psi\in W^{2,1}(\R)$ be an analytic wavelet satisfying \textnormal{(N)} and \textnormal{(M)}. If $\psi(t_0)=0$ and $\psi'(t_0)\neq0$ for some $t_0\in\R$, then there is a constant $C>0$ such that
    \[ Sf((\varepsilon,\kappa))\leq C\|f\|_{L^1} \]
    for every $f\in L^1(\R)$ and all $\varepsilon,\kappa>0$.
\end{proposition}

The precise alternative to the regular-modulus regime rests on the exact small-scale asymptotics of \cref{prop:zero-set-asymptotic}: for every $F\in W^{2,1}(\R)$, with $Z_1(F)$ denoting the set of simple real zeros of $F$,
\begin{equation*}
    \lim_{s\downarrow0}s^{-2}\Phi_s(F)=2\|Q\|_{L^1}\sum_{t\in Z_1(F)}|F'(t)|,\qquad \sum_{t\in Z_1(F)}|F'(t)|\leq\|F''\|_{L^1},
\end{equation*}
and $|F|\in W^{2,1}(\R)$ precisely when $Z_1(F)$ is empty. Applied to $F=\psi$, this yields the following dichotomy for $\psi\in W^{2,1}(\R)$, with no restriction on the real zero set.

\begin{corollary}[Dichotomy governed by simple real zeros]\label{cor:zero-set-dichotomy}
    Let $\psi\in W^{2,1}(\R)$ be an analytic wavelet with real-valued Fourier transform, satisfying \textnormal{(N)} and \textnormal{(M)}.
    
    Then \textnormal{(R)} holds if and only if $\psi$ has no simple real zero. Moreover, the following alternatives are mutually exclusive and exhaustive:
    \begin{enumerate}[label=\textnormal{(\roman*)}]
        \item If $\psi$ has a simple real zero, there is $C>0$ such that $Sf((\varepsilon,\kappa))\leq C\|f\|_{L^1}$ for every $f\in L^1(\R)$ and all $\varepsilon,\kappa>0$.
        \item If $\psi$ has no simple real zero, then for every pair of sequences of positive numbers with $\varepsilon_n\to0$ and $\sup_n\kappa_n/\varepsilon_n=\infty$, the coefficients $Sf((\varepsilon_n,\kappa_n))$ are unbounded for a dense $G_\delta$ set of real integrable inputs.
    \end{enumerate}
\end{corollary}

For instance, the Cauchy wavelets discussed after \cref{thm:bruna-iff} have no real zeros and fall under (ii), whereas the wavelet $\psi_m$ introduced above, whose profile differs from the Cauchy profile by the factor $\xi-m$, has a single simple real zero and falls under (i). 

Nevertheless, even when the wavelet of a tight pair has a simple real zero, uniform boundedness of its depth-two coefficients is not enough to restore continuity of the completed transform:

\begin{theorem}[Discontinuity for every tight pair]\label{thm:universal}
    Let $\psi\in W^{2,1}(\R)$ be an analytic wavelet with real-valued Fourier transform satisfying \textnormal{(N)} and \textnormal{(M)}, and let $\chi\in L^2(\R)$ be such that $(\psi,\chi)$ is tight. There exist a sequence of dyadic depth-two paths $p_n=(2^{-n},\kappa_n)$ converging to $\emptyword$ and a dense $G_\delta$ set $\mathcal G\subset L^1(\R;\R)$ such that $Sf(p_n)$ does not converge to $|\int_\R f|$ for any $f\in\mathcal G$. The set $\mathcal G$ can be chosen so that $\mathcal G\cap W^{\infty,1}_+(\R)$ is a dense $G_\delta$ in $W^{\infty,1}_+(\R)$ with its relative Sobolev topology. In particular, $\Sbar f$ is discontinuous at $\emptyword$ for every $f\in\mathcal G$.

    More precisely, the paths and $\mathcal G$ can be chosen so that, for all $f\in\mathcal G$, $\limsup_{n\to\infty}Sf(p_n)=\infty$ if $\psi$ has no simple real zero, and $\liminf_{n\to\infty}Sf(p_n)=0$ if $\psi$ has a simple real zero, in which case all depth-two coefficients remain bounded by \cref{prop:zero-cap}.
\end{theorem}

In other words, within the stated regularity class, tightness does not prevent generic discontinuity at the empty path, and a simple real zero only changes the mechanism of failure along depth-two paths: from unbounded coefficients to bounded coefficients that do not converge to $|\int_\R f|$. Both mechanisms occur for tight pairs: the wavelet of \cref{thm:main} has no real zeros, while \cref{prop:tight-zero} provides, by dyadic normalization of the profile $\xi^4(\xi-a)\e^{-\xi}$ for a suitable $a>0$, a tight pair whose wavelet has a simple real zero. 

The proof of \cref{thm:universal} relies on a generic zero-avoidance lemma (\cref{lem:generic-zero-free}), by which the first wavelet responses $D_\varepsilon f*\psi$ have no real zeros at countably many prescribed scales $\varepsilon$ for a dense $G_\delta$ set of inputs. 

At closer inspection, it turns out that both alternatives are in fact governed by the Dirac normalizer alone; to make this precise, we define the \emph{worst-case amplification} at relative scale $s>0$ by
\begin{equation*}
    \mathfrak A_\psi(s)\coloneqq\sup\left\{Sf((\varepsilon,\kappa)):f\in L^1(\R),\ \|f\|_{L^1}\leq1,\ \varepsilon,\kappa>0,\ \varepsilon/\kappa=s\right\}.
\end{equation*}

\begin{proposition}[Worst-case amplification]\label{prop:amplification}
    Let $\psi\in W^{2,1}(\R)$ be an analytic wavelet with real-valued Fourier transform, satisfying \textnormal{(N)} and \textnormal{(M)}, and let $Q(t)\coloneqq\int_{-\infty}^t(t-u)\psi(u)\dd u$ be its second primitive. Then there are $c>0$ and $s_0\in(0,1]$ such that
    \begin{equation*}
        c\,\frac{s^2}{\Phi_s(\psi)}\leq\mathfrak A_\psi(s)\leq2\|Q\|_{L^1}\|\psi''\|_{L^1}\,\frac{s^2}{\Phi_s(\psi)}\qquad(0<s\leq s_0),
    \end{equation*}
    where the upper bound holds for every $s>0$. In particular, $\mathfrak A_\psi$ is bounded on $(0,\infty)$ if and only if $\psi$ has a simple real zero, in which case
    \begin{equation*}
        \limsup_{s\downarrow0}\mathfrak A_\psi(s)\leq\frac{\|\psi''\|_{L^1}}{\sum_{t\in Z_1(\psi)}|\psi'(t)|},
    \end{equation*}
    where $Z_1(\psi)$ denotes the set of simple real zeros of $\psi$.
\end{proposition}

The amplification is therefore of exact order $s^2/\Phi_s(\psi)$; under (R) it blows up as $s\downarrow0$ at the rate at which the normalizer becomes $o(s^2)$, which is the ultimate source of the generic unboundedness in \cref{thm:bruna-iff}(ii). A simple real zero instead keeps it bounded, with an explicit asymptotic upper bound that is at least $1$, since $\sum_{t\in Z_1(\psi)}|\psi'(t)|\leq\|\psi''\|_{L^1}$; for the wavelet $\psi_m$ introduced above this bound coincides with $\|\psi_m''\|_{L^1}/(2\pi\,m!)$.

\subsection{Admissible systems with unbounded coefficients}\label{subsec:construction}

To place our construction within the original setting of Mallat's conjecture, we are required to enforce the following wavelet admissibility condition \cite[(2.27)--(2.28)]{Mallat2012}:

\begin{taggedassumption}{(A)}\label{ass:admissibility}
    An analytic wavelet with real-valued positive-frequency profile $h$ satisfies Assumption \textnormal{(A)} if there exist $\eta\in\R$ and a nonnegative $\rho\in L^1(\R)\cap L^2(\R)$ such that
\begin{equation*}
    \wh\rho(0)=1,\qquad |\wh\rho(\xi)|^2\leq\frac12\sum_{j=1}^{\infty}h(2^j|\xi|)^2\qquad(\xi\neq0),
\end{equation*}
and
\begin{equation*}
    \inf_{1\leq\xi\leq2}\sum_{j\in\Z}\wh\Psi(2^j\xi)\,h(2^j\xi)^2>0,\qquad \wh\Psi(\xi)\coloneqq|\wh\rho(\xi-\eta)|^2-\sum_{k=1}^{\infty}k\big(1-|\wh\rho(2^{-k}(\xi-\eta))|^2\big).
\end{equation*}
\end{taggedassumption}

For a tight pair $(\psi,\chi)$ we see that the right-hand side of the bound on $|\wh\rho(\xi)|^2$ equals $|\wh\chi(2\xi)|^2$ by \eqref{eq:LP}, thus the constraint on $\rho$ reads $|\wh\rho(\xi)|\leq|\wh\chi(2\xi)|$. The change of frequency variable from Mallat's formulation is detailed in Appendix~\ref{app:admissibility}.

Since a simple real zero of $\psi$ rules out unboundedness, it is natural to consider wavelets without real zeros, whose moduli satisfy (R) as soon as $\psi\in W^{2,1}(\R)$ (\cref{lem:complex-modulus-BV}). The following result shows that such wavelets are compatible with tightness, preservation of the $L^2$ norm by the windowed transform, and Mallat's admissibility condition (A).

\begin{theorem}[Admissible systems with unbounded coefficients]\label{thm:main}
    There exist an analytic wavelet $\psi$ and a real even low-pass filter $\chi$, both in $L^1(\R)\cap L^2(\R)$, with the following properties.
    \begin{enumerate}[label=\textnormal{(\roman*)}]
        \item The pair $(\psi,\chi)$ is tight, its wavelet profile $h$ is positive on $(0,\infty)$, and $\wh\chi(0)=1$. The associated windowed scattering transform preserves the norm of every real $f\in L^2(\R)$ at each resolution $J\in\Z$.
        \item The functions $\psi$ and $\chi$ are twice continuously differentiable, and their derivatives of order at most two are $O((1+|t|)^{-3})$. The wavelet $\psi$ has no real zeros and satisfies
        \begin{equation*}
            \int_\R(1+t^2)|\psi(t)|\dd t<\infty \quad \text{ and } \quad |\psi|\in W^{2,1}(\R).
        \end{equation*}
        \item The wavelet $\psi$ satisfies the admissibility condition (A).
        \item For every sequence of depth-two paths $(\varepsilon_n,\kappa_n)\in\Lambda^2$ with $\varepsilon_n\to0$ and $\sup_{n\in\N}\kappa_n/\varepsilon_n=\infty$, there is a dense $G_\delta$ set $\mathcal G\subset L^1(\R;\R)$ such that
        \[ \limsup_{n\to\infty}Sf((\varepsilon_n,\kappa_n))=\infty\qquad(f\in\mathcal G). \]
        The intersection $\mathcal G\cap W^{\infty,1}_+(\R)$ is a dense $G_\delta$ in $W^{\infty,1}_+(\R)$ with its relative Sobolev topology. In particular, $\Sbar f$ is discontinuous at $\emptyword$ for every $f\in\mathcal G$.
    \end{enumerate}
\end{theorem}

Parts (i)--(iii) show that $(\psi,\chi)$ satisfies the assumptions under which Mallat formulates his conjecture in dimension one, namely the hypotheses of \cite[Theorem 2.6]{Mallat2012} together with the nondegeneracy condition (N), as verified in the proof of \cref{thm:main}. Part (iv) therefore disproves the continuity clause of Mallat's conjecture in dimension one. The construction in Appendix~\ref{app:construction} starts from the explicit profile
\begin{equation*}
    h_0(\xi)=\frac{\beta\,\xi^4}{\sqrt{(1+\xi^8)(1+2^{-8}\xi^8)}},\qquad\beta=\sqrt{2(1-2^{-8})},
\end{equation*}
whose admissibility we verify analytically, and removes possible real zeros of the wavelet by a small rotation of the profile at two dyadically related frequencies, preserving the Littlewood--Paley identity and admissibility. Although the unrotated pair already yields generic discontinuity by \cref{thm:universal}, the rotation guarantees the stronger conclusion of generic unboundedness without determining whether the original wavelet has simple real zeros.

The failure of continuity is not confined to this construction. Mallat's standing assumptions\footnote{In \cite[Section 2.3, footnote 3]{NicolaTrapasso2023} the authors observed that the decay $O((1+|x|)^{-d-3})$ rather than $O((1+|x|)^{-d-2})$ seems to be needed in Mallat's proof of stability to deformations, namely for the convergence of the integral in \cite[(E.26)]{Mallat2012} and for the estimates leading to \cite[(E.31)]{Mallat2012}. In dimension one this strengthened assumption corresponds to $\delta=1$ in \cref{cor:mallat-setting}, which therefore covers it, while also allowing any $\delta\in(0,1)$.} require derivatives of order at most two in $O((1+|t|)^{-3})$, and any faster polynomial decay of the analytic mother wavelet and its first two derivatives suffices for the regularity and moment assumptions of \cref{thm:universal}.

\begin{corollary}[Mallat's setting]\label{cor:mallat-setting}
    Let $(\psi,\chi)$ be a tight pair with $\chi\in L^2(\R)$, where $\psi$ is an analytic wavelet with real-valued Fourier transform satisfying \textnormal{(N)}. If $\psi$ is twice continuously differentiable with $\psi^{(j)}(t)=O((1+|t|)^{-3-\delta})$ for $j\in\{0,1,2\}$ and some $\delta>0$, then the conclusions of \cref{thm:universal} hold, whether or not $\psi$ satisfies \textnormal{(A)}. In particular, the continuity clause of Mallat's conjecture fails for every pair satisfying his one-dimensional hypotheses whose mother wavelet is analytic and satisfies the decay bounds above. The pair of \cref{thm:main} satisfies these bounds with $\delta=2$.
\end{corollary}

Our argument for discontinuity along depth-two paths does not cover the borderline exponent $3$, since for $\psi(t)=O((1+|t|)^{-3})$ the bound $|Q(t)|\leq\int_{|u|\geq|t|}|u||\psi(u)|\dd u$ only gives $Q(t)=O(|t|^{-1})$, which does not guarantee that $Q\in L^1(\R)$. Remarkably, \cref{cor:mallat-setting} applies to a standard wavelet family in the scattering literature, namely that generated by the analytic Battle-Lemari\'e wavelet, whose derivatives of orders $j\in\{0,1,2\}$ decay as $O((1+|t|)^{-5-j})$ and which forms a tight pair with a dilate of the Battle-Lemari\'e scaling function (\cref{sec:further}).

We would like to emphasize that the admissibility condition (A) in \cite{Mallat2012} serves as a quantitative sufficient condition for the propagation of scattering energy toward low frequencies, yielding a bound on the propagated energy \cite[Lemma 2.8]{Mallat2012} and norm preservation of the windowed scattering transform \cite[Theorem 2.6]{Mallat2012}, which Mallat uses in his analysis of the completed transform \cite[Proposition 3.3]{Mallat2012}. Qualitative norm preservation is now known under weaker assumptions, namely for every Parseval scattering filter bank whose low-pass filter does not vanish at the origin \cite[Theorem 1.4]{Getter2026}, and \cref{prop:getter-admissibility} deduces from it that every tight pair with $\psi,\chi\in L^1(\R)\cap L^2(\R)$ and $\wh\chi(0)\neq0$ preserves the $L^2$ norm of real inputs at each resolution, without (A). Moreover, Mallat's limiting translation invariance, whose original proof also relies on (A), has been recently proved without this condition in \cite{CzajaKolstoeKoralov2024}. \Cref{thm:main} ultimately shows that even the quantitative control provided by (A) is not enough to restore continuity, since individual coefficients can be unbounded despite energy conservation when the Dirac normalizer is of smaller order than the numerator (\cref{subsec:heuristic}).

\subsection{Proof strategy}\label{subsec:heuristic}

The proofs of discontinuity along depth-two paths rely on the small-scale behavior of $\Phi_s(F)=\||F|*D_s\psi\|_{L^1}$. Under \textnormal{(M)}, \cref{prop:zero-set-asymptotic} expresses the limit of $s^{-2}\Phi_s(F)$ as $s\downarrow0$ in terms of the simple real zeros of $F\in W^{2,1}(\R)$. When $\psi$ has no simple real zero we have $\Phi_s(\psi)=o(s^2)$, whereas the first wavelet response $g*\psi$ of a suitable nonnegative $g\in C_c^\infty(\R)$ has a simple real zero, hence $\Phi_s(g*\psi)\gtrsim s^2$ (\cref{lem:positive-template}). The corner of $|g*\psi|$ thus dominates the normalizer, and small translated and rescaled copies of $g$ yield generic unboundedness by a Baire category argument. On the other hand, if $\psi$ has a simple real zero then the corner lies in $|\psi|$ itself and makes the Dirac normalizer of exact order $s^2$, which rules out unboundedness of the associated nonwindowed scattering coefficients. In this case, a transversality argument makes the first wavelet responses generically zero-free (\cref{lem:generic-zero-free}); hence their second-layer numerators are $o(s^2)$ and a diagonal choice of the second frequencies followed by Baire's theorem produces one sequence of paths along which the coefficients have limit inferior zero. The two mechanisms are thus governed by the same asymptotic formula, but lead respectively to unbounded coefficients and to bounded coefficients failing to converge to $|\int_\R f|$.

\section{Preparation}
\label{sec:preliminaries}

\subsection{Notation}\label{subsec:notation}

For $g\in L^1(\R)$ we use the Fourier transform
\[ \wh g(\xi)\coloneqq\int_\R g(t)\e^{-2\pi\iu t\xi}\dd t. \]
For $\varepsilon>0$ and $y\in\R$, the normalized dilation and translation are defined by
\begin{equation*}
    D_\varepsilon g(t)=\varepsilon^{-1}g(t/\varepsilon),\qquad T_yg(t)\coloneqq g(t-y).
\end{equation*}
In particular, $\psi_\lambda=D_{1/\lambda}\psi$. Function spaces are complex-valued unless a real-valued restriction is stated explicitly. All $L^p$ and Sobolev norms refer to $\R$ unless another domain is displayed. The total variation of a finite measure $\nu$ is denoted by $\|\nu\|_{\mathcal M}$.

Given $X,Y\geq0$, we write $X\lesssim Y$ if $X\leq CY$ for a constant $C>0$ that may change from line to line, with possible dependence on relevant parameters indicated by a subscript.

\subsection{Tight pairs and energy}

The identities \eqref{eq:LP} express the Littlewood-Paley condition of \cite[Proposition 2.1]{Mallat2012} in dimension one for real inputs, the factor $1/2$ accounting for the fact that a real input carries half of its energy at positive frequencies. Indeed, since $|\wh g|$ is even for real $g$, Plancherel's theorem and \eqref{eq:LP} yield the energy identity
\begin{equation}\label{eq:one-step}
    \|g\|_{L^2}^2=\|g*\chi_J\|_{L^2}^2+\sum_{\lambda\in\Lambda_J}\|g*\psi_\lambda\|_{L^2}^2,
\end{equation}
for every real $g\in L^2(\R)$ at every resolution $J\in\Z$. The next result isolates the consequence of \cite[Theorem 1.4]{Getter2026} that is needed below.

\begin{proposition}\label{prop:getter-admissibility}
    Let $(\psi,\chi)$ be a tight pair with $\psi,\chi\in L^1(\R)\cap L^2(\R)$ and $\wh\chi(0)\neq0$. Then, for every $J\in\Z$ and every real $f\in L^2(\R)$,
    \[ \sum_{p\in\Lambda_J^*}\|S_{\chi_J}[p]f\|_{L^2}^2=\|f\|_{L^2}^2. \]
\end{proposition}

\begin{proof}
    The filters $\psi_{j,+}\coloneqq2^{-1/2}\psi_{2^j}$ and $\psi_{j,-}\coloneqq2^{-1/2}\overline{\psi_{2^j}}$ for $j>-J$, whose Fourier transforms are supported in $[0,\infty)$ and $(-\infty,0]$, respectively, form together with $\chi_J$ a scattering filter bank in the sense of \cite[Definition 1.1]{Getter2026}. All of them belong to $L^1(\R)\cap L^2(\R)$, and by \eqref{eq:LP} they satisfy
    \[ |\wh{\chi_J}(\xi)|^2+\sum_{j=1-J}^{\infty}\big(|\wh{\psi_{j,+}}(\xi)|^2+|\wh{\psi_{j,-}}(\xi)|^2\big)=|\wh\chi(2^J\xi)|^2+\frac12\sum_{j=1-J}^{\infty}|h(2^{-j}|\xi|)|^2=1 \]
    for almost every $\xi\in\R$. Since moreover $\wh{\chi_J}(0)\neq0$, the scattering transform of this filter bank, whose paths run over both orientations, preserves the $L^2$ norm by \cite[Theorem 1.4]{Getter2026}. For a real input, the responses to $\psi_{j,+}$ and $\psi_{j,-}$ are complex conjugate at every layer, since all later inputs are nonnegative. Each one-sided path $p$ of length $m$ therefore corresponds to $2^m$ oriented cascades equal to $2^{-m/2}U[p]f$, whose squared windowed norms add up to $\|S_{\chi_J}[p]f\|_{L^2}^2$.
\end{proof}

\subsection{The completed transform near the empty path}
\label{subsec:completed}

The distance formula below specializes \cite[Proposition 3.2]{Mallat2012} to the empty path. The calculation of the finite-path values follows \cite[Proposition 3.4]{Mallat2012}, with a correction at the empty path.

\begin{lemma}\label{lem:root-value}
    Let $(\psi,\chi)$ be a tight pair with $\chi\in L^2(\R)$ and $h\neq0$ almost everywhere on $(0,\infty)$. Then, for every $f\in L^1(\R)$ and every nonempty finite path $p=(\lambda_1,\ldots,\lambda_m)$,
    \begin{equation*}
        d(p,\emptyword)=\lambda_1\|\chi\|_{L^2}^2,\qquad \Sbar f(p)=Sf(p),\qquad \Sbar f(\emptyword)=\Big|\int_\R f\Big|.
    \end{equation*}
    The distance formula also holds for every infinite path with first frequency $\lambda_1$.
\end{lemma}

\begin{proof}
    The only cylinders containing $\emptyword$ are the $C_J(\emptyword)$, which contain $p$ precisely when $\lambda_1\leq2^{-J}$ and carry the mass $\|\chi_J\|_{L^2}^2=2^{-J}\|\chi\|_{L^2}^2$. Since $\lambda_1$ is dyadic, the minimum in \eqref{eq:path-distance} is attained when $2^{-J}=\lambda_1$.

    Plancherel's theorem and the change of variables $\xi=2^{-J}u$ yield, for any nonzero $\chi\in L^2(\R)$ and $g\in L^1(\R)$,
    \begin{equation*}
        \frac{\|g*\chi_J\|_{L^2}^2}{\|\chi_J\|_{L^2}^2}=\frac{1}{\|\chi\|_{L^2}^2}\int_\R|\wh g(2^{-J}u)|^2|\wh\chi(u)|^2\dd u\longrightarrow\Big|\int_\R g\Big|^2,
    \end{equation*}
    by dominated convergence, since $\wh g$ is bounded and continuous. At the empty path, applying this limit to \eqref{eq:completed-transform} yields
    \begin{equation*}
        \Sbar_Jf(\emptyword)=\frac{\|f*\chi_J\|_{L^2}}{\|\chi_J\|_{L^2}}\longrightarrow\Big|\int_\R f\Big|.
    \end{equation*}
    Every nonempty finite path $p$ belongs to $\Lambda_J^*$ for all sufficiently large $J$, and the same calculation applied to $g=U[p]f$ and $g=U[p]\delta$ yields $\Sbar_Jf(p)\to Sf(p)$, since both functions are nonnegative and integrable and $U[p]\delta$ is nonzero by \cite[Proposition 3.1]{Mallat2012}.
\end{proof}

\begin{remark}[The integral coefficient at the empty path]\label{rem:root}
    Mallat's formula \cite[(3.12)]{Mallat2012} identifies $\lim_{J\to\infty}\Sbar_Jf(p)$ with the integral coefficient \eqref{eq:S-def} for every finite path $p$. Bruna also uses the integral coefficient at every finite base path in \cite[Theorem 2.5.1]{Bruna2013}, where the proof applies \cite[Lemma 2.5.2]{Bruna2013} to nonnegative propagated inputs. At the empty path, $U[\emptyword]f=f$, so the integral coefficient \eqref{eq:S-def} equals $\int_\R f$, whereas the normalized windowed norms converge to $|\int_\R f|$. This accounts for the modulus in \cref{thm:bruna-iff}(i).
\end{remark}

We also comment on the second clause of Mallat's conjecture, which is not addressed in this note.

\begin{remark}[The exceptional-set clause]\label{rem:exceptional-set}
    Mallat's conjecture \cite[Conjecture 3.8]{Mallat2012} contains a further clause: in dimension one it asserts that for every real $f\in L^1(\R)$ there is a family $(\Omega_J^f)_{J\in\Z}$ of sets of exceptional paths $\Omega_J^f\subset\Lambda_J^*$ satisfying the condition in \cite[(3.15)]{Mallat2012}, namely
    \begin{equation}\label{eq:Mallat-315}
        \begin{gathered}
            \lim_{J\to\infty}\sum_{p\in\Omega_J^f}\|S_{\chi_J}[p]f\|_{L^2}^2=0, \\
            \lim_{J\to\infty}\sup_{p\in\Lambda_J^*\setminus\Omega_J^f}\bigg\|\frac{S_{\chi_J}[p]f}{\|S_{\chi_J}[p]f\|_{L^2}}-\frac{S_{\chi_J}[p]\delta}{\|S_{\chi_J}[p]\delta\|_{L^2}}\bigg\|_{L^2}=0.
        \end{gathered}
    \end{equation}
    Since paths with $S_{\chi_J}[p]f=0$ contribute no energy to the first sum, we include all such paths in $\Omega_J^f$. If $\Omega_J^f=\Lambda_J^*$, we take the supremum in the second limit to be zero. Before stating the conjecture, Mallat observes that individual normalized channels may fail to converge along resolution-dependent paths that are not frequency decreasing, and this clause asks whether such channels carry asymptotically negligible energy.

    Our results leave this clause unresolved. If $(\psi,\chi)$ is tight with $h\in L^2(0,\infty)$, however, iterating \eqref{eq:one-step} as in \cite[(2.32)]{Mallat2012} for the nonnegative input $U[2^{-n}]f\in L^2(\R)$ shows that, for every $f\in L^1(\R)$ and $J>n$, the paths in $\Lambda_J^*$ with first frequency $2^{-n}$ carry total windowed energy at most 
    \[\|f*\psi_{2^{-n}}\|_{L^2}^2\leq2^{-n}\|h\|_{L^2(0,\infty)}^2\|f\|_{L^1}^2.\] 
    Summing over $n\geq N$, the paths with first frequency at most $2^{-N}$ carry total windowed energy at most $2^{1-N}\|h\|_{L^2(0,\infty)}^2\|f\|_{L^1}^2$, uniformly in the resolution, so in the setting of \cref{cor:local-unbounded}, the unbounded coefficients along $(2^{-n},\kappa)$ with fixed dyadic $\kappa$ occur in subtrees whose total windowed energy tends to zero.
\end{remark}

\section{The depth-two mechanism}
\label{sec:mechanism}

We now express the depth-two coefficients in terms of the relative scale $s=\varepsilon/\kappa$ and estimate the numerator and the Dirac normalizer, first for relative scales bounded away from zero (\cref{subsec:scale-reduction}) and then in the regime $s\downarrow0$ (\cref{subsec:small-scales}). Regularity of the modulus controls the upper bounds for small $s$, and for $F\in W^{2,1}(\R)$ the simple real zeros of $F$ determine the quadratic term in $\Phi_s(F)$. The scale reduction in \cref{lem:scale-covariance} and the lower bound in \cref{lem:bounded-frequency-rise-uniform} largely follow the strategy in \cite[Section 2.5]{Bruna2013}; we include these proofs to fix the normalization, establish positivity under our Fourier assumptions, and extend the argument to arbitrary positive scales.

\subsection{Scale reduction and bounded frequency rise}\label{subsec:scale-reduction}

We begin with the scale reduction, which expresses the depth-two coefficients through the functional $\Phi_s$ and records its Lipschitz continuity in the input.

\begin{lemma}\label{lem:scale-covariance}
    Given $\psi\in L^1(\R)$, define $\Phi_s(g)\coloneqq\||g|*D_s\psi\|_{L^1}$ for $s>0$ and $g\in L^1(\R)$. If $\varepsilon,\kappa>0$, $s=\varepsilon/\kappa$, and $\Phi_s(\psi)>0$, then, for every $f\in L^1(\R)$,
    \begin{equation}\label{eq:scale-covariance}
        Sf((\varepsilon,\kappa))=\frac{\Phi_s(D_\varepsilon f*\psi)}{\Phi_s(\psi)}.
    \end{equation}
    For every $s>0$ and all $f,g\in L^1(\R)$, the functional $\Phi_s$ satisfies
    \[ |\Phi_s(f)-\Phi_s(g)|\leq\|\psi\|_{L^1}\|f-g\|_{L^1}. \]
    For every $\varepsilon,\kappa>0$ with $s=\varepsilon/\kappa$ and $\Phi_s(\psi)>0$, this implies, for all $f,g\in L^1(\R)$,
    \begin{equation}\label{eq:path-L1-Lipschitz}
        |Sf((\varepsilon,\kappa))-Sg((\varepsilon,\kappa))|\leq\frac{\|\psi\|_{L^1}^2}{\Phi_s(\psi)}\|f-g\|_{L^1}.
    \end{equation}
    Moreover, every $f\in L^1(\R)$ satisfies
    \begin{equation*}
        D_\varepsilon f*\psi\longrightarrow\left(\int_\R f\right)\psi\quad\text{in }L^1(\R)\quad\text{as }\varepsilon\downarrow0.
    \end{equation*}
\end{lemma}

\begin{proof}
    Using $\psi_\varepsilon=D_{\varepsilon^{-1}}\psi$ and changing variables, we obtain
    \begin{equation*}
        |f*\psi_\varepsilon|*\psi_\kappa=D_{\varepsilon^{-1}}\big(|D_\varepsilon f*\psi|*D_s\psi\big).
    \end{equation*}
    Taking $L^1$ norms and repeating the calculation for the Dirac input yields \eqref{eq:scale-covariance}. The Lipschitz estimate for $\Phi_s$ then follows from the reverse triangle inequality, Young's inequality, and $\|D_s\psi\|_{L^1}=\|\psi\|_{L^1}$. To obtain \eqref{eq:path-L1-Lipschitz} it suffices to apply this estimate to $D_\varepsilon f*\psi$ and $D_\varepsilon g*\psi$ and use Young's inequality and the $L^1$ isometry of $D_\varepsilon$.

    For the last claim we resort to the identity
    \[ (D_\varepsilon f*\psi)(y)=\int_\R f(u)\psi(y-\varepsilon u)\dd u, \]
    valid for each $\varepsilon>0$ and almost every $y\in\R$, from which we obtain
    \begin{equation*}
        \left\|D_\varepsilon f*\psi-\left(\int_\R f\right)\psi\right\|_{L^1}\leq\int_\R|f(u)|\|T_{\varepsilon u}\psi-\psi\|_{L^1}\dd u\longrightarrow0
    \end{equation*}
    by continuity of translations in $L^1$ and dominated convergence.
\end{proof}

When $\psi\neq0$ one more change of variables and the convergence in \cref{lem:scale-covariance} yield the depth-one limit
\begin{equation*}
    Sf((\varepsilon))=\frac{\|D_\varepsilon f*\psi\|_{L^1}}{\|\psi\|_{L^1}}\longrightarrow\Big|\int_\R f\Big|\qquad(\varepsilon\downarrow0).
\end{equation*}

The next result shows that the Dirac normalizer stays bounded away from zero as long as the frequency rise stays bounded, that is, for relative scales $s$ bounded away from zero. It is the only place where \textnormal{(N)} enters the bounded case of \cref{thm:bruna-iff}.

\begin{lemma}\label{lem:bounded-frequency-rise-uniform}
    Let $\psi\in L^1(\R)$ be an analytic wavelet with $h\neq0$ almost everywhere on $(0,\infty)$. For every $B\geq1$ there exists $d_B>0$, depending on $B$ and $\psi$, such that
    \[ \Phi_s(\psi)\geq d_B\qquad\text{for every }s\geq B^{-1}. \]
\end{lemma}

\begin{proof}
    For $s>0$ the convolution theorem yields
    \begin{equation*}
        \wh{|\psi|*D_s\psi}(\xi)=\wh{|\psi|}(\xi)h(s\xi)\one_{(0,\infty)}(\xi).
    \end{equation*}
    Since $\wh{|\psi|}$ is continuous with $\wh{|\psi|}(0)=\|\psi\|_{L^1}>0$, it is nonzero on some interval $(0,\delta)$ with $\delta>0$. For every $s>0$ the factor $h(s\xi)$ is nonzero for almost every $\xi$ in that interval, hence $\Phi_s(\psi)>0$. The map $s\mapsto \Phi_s(\psi)$ is also continuous on $(0,\infty)$, because $s\mapsto D_s\psi$ is continuous in $L^1$.

    By the $L^1$ isometry of our dilations and \cref{lem:scale-covariance},
    \begin{equation*}
        \Phi_s(\psi)=\|D_{1/s}|\psi|*\psi\|_{L^1}\longrightarrow\|\psi\|_{L^1}^2\qquad(s\to\infty),
    \end{equation*}
    so $\Phi_s(\psi)$ is bounded away from zero for sufficiently large $s$. Positivity and continuity on the remaining compact interval then yield the uniform lower bound.
\end{proof}

\subsection{Small-scale asymptotics}\label{subsec:small-scales}

We now turn to the regime $s\downarrow0$, where the vanishing moments of $\psi$ play the key role. For later reference we record the well-known fact that every absolutely convergent moment of an analytic wavelet vanishes; this follows by differentiating $\wh\psi$ under the integral sign and observing that each of the resulting continuous derivatives vanishes on $(-\infty,0)$ and hence at the origin.

\begin{lemma}\label{lem:automatic-moments}
    Let $\psi\in L^1(\R)$ be an analytic wavelet and let $k\geq0$ be an integer such that $\int_\R|u|^k|\psi(u)|\dd u<\infty$. Then $\wh\psi\in C^k(\R)$, and for every $j\in\{0,\ldots,k\}$,
    \[ \int_\R u^j\psi(u)\dd u=0. \]
\end{lemma}

These moments yield an $o(s^2)$ bound for smooth envelopes, which under \textnormal{(R)} applies to the Dirac normalizer itself, even when $\psi\notin W^{2,1}(\R)$.

\begin{lemma}\label{lem:second-order-little-o}
    Let $\psi\in L^1(\R)$ be an analytic wavelet with
    \begin{equation*}
        \int_\R(1+u^2)|\psi(u)|\dd u<\infty.
    \end{equation*}
    Then, for every $g\in W^{2,1}(\R)$,
    \[\|g*D_s\psi\|_{L^1}=o(s^2) \quad (s\downarrow0).\] 
    In particular, if $|\psi|\in W^{2,1}(\R)$, then $\Phi_s(\psi)=o(s^2)$ as $s\downarrow0$.
\end{lemma}

\begin{proof}
    Since $g\in W^{2,1}(\R)$, both $g$ and its weak derivative $g'$ have absolutely continuous representatives. Applying the fundamental theorem of calculus twice and subtracting the quadratic term yields, for every $a\in\R$, the identity
    \begin{equation*}
        T_ag-g+ag'-\frac{a^2}{2}g''=a^2\int_0^1(1-\theta)(T_{\theta a}g''-g'')\dd\theta
    \end{equation*}
    in $L^1(\R)$. We take $a=su$ and integrate against $\psi(u)\dd u$. Since the moments of $\psi$ of orders up to the second vanish by \cref{lem:automatic-moments}, the left-hand side integrates to $g*D_s\psi$, and Minkowski's integral inequality yields
    \begin{equation*}
        \frac{\|g*D_s\psi\|_{L^1}}{s^2}\leq\int_\R u^2|\psi(u)|\int_0^1(1-\theta)\|T_{\theta su}g''-g''\|_{L^1}\dd\theta\dd u.
    \end{equation*}
    By continuity of translations in $L^1$, the norm inside the integral tends to zero for every $u\in\R$ and $\theta\in[0,1]$, and it is bounded by $2\|g''\|_{L^1}$. Dominated convergence thus proves the first claim, hence taking $g=|\psi|$ yields the second.
\end{proof}

Upper bounds for numerators require control of the second distributional derivative of a complex modulus. In the real-valued setting, composition with the absolute value preserves the class of Lipschitz functions whose derivative has finite total variation \cite[Theorem 4 and the subsequent example]{BourdaudLanzaDeCristoforisSickel2006}. Related second-order composition results can be found in \cite{SavareTomarelli1998}. The following result, whose proof exploits a regularization of the complex modulus of the type underlying Kato's inequality \cite{Kato1972} (see also \cite[Corollary 1.2]{BrezisPonce2004}), gives the estimate needed here.

\begin{lemma}\label{lem:complex-modulus-BV}
    If $f\in W^{2,1}(\R)$, then the second distributional derivative $|f|''$ is represented by a finite signed Radon measure, and
    \[\||f|''\|_{\mathcal M}\leq2\|f''\|_{L^1}.\]
    If, in addition, the continuously differentiable representative of $f$ has no real zeros, then $|f|\in W^{2,1}(\R)$.
\end{lemma}

\begin{proof}
    Write $u\coloneqq(\Rea f,\Ima f)$, using the continuously differentiable representative of $f$, and set 
    \[r_\delta\coloneqq(|u|^2+\delta^2)^{1/2}\] 
    for $\delta>0$. Since $u'$ is locally absolutely continuous and $r_\delta\geq\delta$, the derivative $r_\delta'=(u\cdot u')/r_\delta$ is locally absolutely continuous and satisfies
    \begin{equation*}
        r_\delta''=\frac{u\cdot u''}{r_\delta}+\frac{|u'|^2r_\delta^2-(u\cdot u')^2}{r_\delta^3}
    \end{equation*}
    almost everywhere. The second term is nonnegative by the Cauchy--Schwarz inequality, and the first is bounded in absolute value by $|u''|$. Hence $r_\delta''\geq-|u''|$, so integrating $|r_\delta''|\leq r_\delta''+2|u''|$ over $(-R,R)$ yields
    \begin{equation*}
        \int_{-R}^R |r_\delta''(t)|\dd t\leq r_\delta'(R)-r_\delta'(-R)+2\int_{-R}^R |u''(t)|\dd t.
    \end{equation*}
    Since $u'\in W^{1,1}(\R;\R^2)$, we have $u'(t)\to0$ as $t\to\pm\infty$. The bound $|r_\delta'|\leq|u'|$ thus makes the boundary terms vanish as $R\to\infty$, and monotone convergence yields
    \[\|r_\delta''\|_{L^1}\leq2\|f''\|_{L^1}\qquad(\delta>0).\]

    The bound $0\leq r_\delta-|f|\leq\delta$ implies that $r_\delta\to|f|$ uniformly as $\delta\downarrow0$. Consequently, $r_\delta''\to|f|''$ in the sense of distributions, and the uniform $L^1$ bound yields
    \begin{equation*}
        |\langle|f|'',\varphi\rangle|\leq2\|f''\|_{L^1}\|\varphi\|_{L^\infty}\qquad(\varphi\in C_c^\infty(\R)).
    \end{equation*}
    By density, $|f|''$ extends to a bounded functional on $C_0(\R)$, and the Riesz representation theorem proves the first claim.

    If $f$ has no real zeros, then $|u|$ is bounded away from zero on each compact interval, so the derivative $|f|'=(u\cdot u')/|u|$ is locally absolutely continuous. The measure $|f|''$ is therefore absolutely continuous on each bounded interval and hence on $\R$, with an $L^1$ density by the total variation bound. Together with $\bigl|\,|f|'\,\bigr|\leq|f'|$ and $|f|\in L^1(\R)$, this proves that $|f|\in W^{2,1}(\R)$.
\end{proof}

For the classical representation of rapidly decaying wavelets with vanishing moments as derivatives of decaying functions, see \cite[Theorem 6.2]{MallatTour}. Combining \cref{lem:complex-modulus-BV} with the second primitive $Q$ of $\psi$ introduced in \cref{subsec:modulus}, we obtain an upper bound of order $s^2$ for $\Phi_s(f)$ that holds for every $s>0$ and every $f\in W^{2,1}(\R)$, even when $|f|\notin W^{2,1}(\R)$ and \cref{lem:second-order-little-o} cannot be applied to $|f|$.

\begin{lemma}\label{lem:numerator-upper}
    Let $\psi\in L^1(\R)$ be an analytic wavelet with $\int_\R(1+u^2)|\psi(u)|\dd u<\infty$, and define
    \[ Q(t)\coloneqq\int_{-\infty}^t(t-u)\psi(u)\dd u, \quad t\in\R. \]
    Then $Q\in L^1(\R)$ with
    \[ \|Q\|_{L^1}\leq\int_\R u^2|\psi(u)|\dd u. \]
    Moreover, for every $f\in W^{2,1}(\R)$ and $s>0$ we have
    \begin{equation}\label{eq:numerator-upper}
        \Phi_s(f)\leq2s^2\|Q\|_{L^1}\|f''\|_{L^1}.
    \end{equation}
\end{lemma}

\begin{proof}
    The finite first absolute moment of $\psi$ permits the use of Fubini's theorem in the identity
    \[Q(t)=\int_{-\infty}^t\int_{-\infty}^v\psi(u)\dd u\dd v.\]
    The inner primitive is locally absolutely continuous with derivative $\psi$, so $Q''=\psi$ in the sense of distributions.

    To bound $Q$ in $L^1$, note that its defining formula gives $|Q(t)|\leq\int_{-\infty}^t|u||\psi(u)|\dd u$ for $t<0$. Since the zeroth and first moments of $\psi$ vanish by \cref{lem:automatic-moments}, we also have
    \[Q(t)=\int_t^\infty(u-t)\psi(u)\dd u,\]
    which gives $|Q(t)|\leq\int_t^\infty u|\psi(u)|\dd u$ for $t>0$. Integrating these two bounds and applying Tonelli's theorem yields the stated estimate for $\|Q\|_{L^1}$.

    Now fix $f\in W^{2,1}(\R)$ and $s>0$. By \cref{lem:complex-modulus-BV}, $|f|''$ is a finite signed Radon measure, so $|f|''*D_sQ$ belongs to $L^1(\R)$. Using $Q''=\psi$ and the Fourier transform rule for dilations, we obtain
    \begin{equation*}
        \wh{|f|*D_s\psi}(\xi)=\wh{|f|}(\xi)\wh\psi(s\xi)=s^2\wh{|f|''}(\xi)\wh Q(s\xi).
    \end{equation*}
    The last expression is the Fourier transform of $s^2|f|''*D_sQ$. By injectivity of the Fourier transform on $L^1(\R)$,
    \[|f|*D_s\psi=s^2|f|''*D_sQ.\]
    Young's inequality for convolution with a finite measure and \cref{lem:complex-modulus-BV} now yield
    \begin{equation*}
        \Phi_s(f)\leq s^2\bigl\|\,|f|''\,\bigr\|_{\mathcal M}\|Q\|_{L^1}\leq2s^2\|Q\|_{L^1}\|f''\|_{L^1}.
    \end{equation*}
\end{proof}

By \cref{lem:numerator-upper}, $\Phi_s(F)=O(s^2)$ for every $F\in W^{2,1}(\R)$, while \cref{lem:second-order-little-o} yields $\Phi_s(F)=o(s^2)$ whenever $|F|\in W^{2,1}(\R)$. The detection of local singularities through the decay of wavelet coefficients is a well-known topic \cite{Jaffard1991,MallatHwang1992}; the following result, which plays a central role in the discontinuity mechanisms of \cref{thm:universal}, instead identifies an exact global $L^1$ asymptotic governed by the corners of the envelope $|F|$, showing that only the simple real zeros of $F$ contribute to the quadratic term. 

\begin{proposition}\label{prop:zero-set-asymptotic}
    Let $\psi\in L^1(\R)$ be an analytic wavelet with finite second absolute moment, and let $Q$ be as in \cref{lem:numerator-upper}. For $F\in W^{2,1}(\R)$, define
    \[Z_1(F)\coloneqq\{t\in\R:F(t)=0,\ F'(t)\neq0\}\]
    using the continuously differentiable representative of $F$. Then $Z_1(F)$ is at most countable and
    \begin{equation*}
        \lim_{s\downarrow0}s^{-2}\Phi_s(F)=2\|Q\|_{L^1}\sum_{t\in Z_1(F)}|F'(t)|,\qquad \sum_{t\in Z_1(F)}|F'(t)|\leq\|F''\|_{L^1}.
    \end{equation*}
    Moreover, $|F|\in W^{2,1}(\R)$ if and only if $Z_1(F)=\varnothing$.
\end{proposition}

\begin{proof}
    Since the modulus is Lipschitz, $|F|\in W^{1,1}(\R)$ and $\bigl|\,|F|'\,\bigr|\leq|F'|$ almost everywhere. By \cref{lem:complex-modulus-BV}, $\mu\coloneqq|F|''$ is a finite signed Radon measure with $\|\mu\|_{\mathcal M}\leq2\|F''\|_{L^1}$, so $|F|'\in BV(\R)$. Set $Z\coloneqq\{t\in\R:F(t)=0\}$ and $\Omega\coloneqq\R\setminus Z$. The open set $\Omega$ has at most countably many connected components $I=(a_I,b_I)$. Since $F$ does not vanish on $I$, the derivative $|F|'$ is locally absolutely continuous there. Thus the restriction of $\mu$ to $\Omega$ has a density $g\in L^1(\Omega)$, which we extend by zero on $Z$.

    For each $t\in Z_1(F)$, the expansion $F(t+r)=rF'(t)+o(|r|)$ shows that $t$ is isolated in $Z$. Hence $Z_1(F)$ is at most countable. Using the same expansion and the continuity of $F'$ in the formula $|F|'=\Rea(\overline F F')/|F|$ on $\Omega$ yields
    \[|F|'(t+)=|F'(t)|,\qquad |F|'(t-)=-|F'(t)|.\]
    The jump formula for $BV$ functions gives $\mu(\{t\})=2|F'(t)|$. The sum of these masses is bounded by $\|\mu\|_{\mathcal M}$, which proves the asserted bound on the sum over $Z_1(F)$. At each $t\in Z\setminus Z_1(F)$, we have $|F(t+r)|=o(|r|)$ as $r\to0$, so $|F|$ is differentiable at $t$ with derivative zero. In particular, $|F|'=0$ almost everywhere on $Z$.

    Fix $\varphi\in C_c^\infty(\R)$. Every finite endpoint of a component $I$ lies in $Z$. If the endpoint lies outside $Z_1(F)$, the one-sided limit of $|F|'$ is zero by the bound $\bigl|\,|F|'\,\bigr|\leq|F'|$ on $I$ and the continuity of $F'$. Integrating by parts on compact subintervals of $I$ and passing to the endpoints using the one-sided limits and the integrability of $|F|'$ and $g$ yields
    \begin{equation*}
        -\int_I |F|'(t)\varphi'(t)\dd t=\int_I g(t)\varphi(t)\dd t+|F'(a_I)|\varphi(a_I)+|F'(b_I)|\varphi(b_I),
    \end{equation*}
    where terms at infinite endpoints vanish by compact support of $\varphi$. The integrals are absolutely summable over $I$. The boundary terms are also absolutely summable, since each simple zero is an endpoint of exactly two components and $\sum_{t\in Z_1(F)}|F'(t)|<\infty$. Summing over $I$ and using $|F|'=0$ almost everywhere on $Z$ therefore gives the measure identity
    \[\mu=g(t)\dd t+2\sum_{t\in Z_1(F)}|F'(t)|\delta_t.\]
    In particular, the Cantor part of $\mu$ vanishes \cite[Chapter 3]{AmbrosioFuscoPallara2000}. Since $|F|\in W^{1,1}(\R)$, the same identity shows that $|F|\in W^{2,1}(\R)$ if and only if $Z_1(F)=\varnothing$.

    It remains to prove the asymptotic formula. The identity $\wh\psi(\xi)=(2\pi\iu\xi)^2\wh Q(\xi)$ shows that $\wh Q$ vanishes on $(-\infty,0)$, where $\wh\psi$ vanishes. By continuity at zero, $\int_\R Q=\wh Q(0)=0$. Combining the measure decomposition with the convolution identity in the proof of \cref{lem:numerator-upper} yields
    \begin{equation*}
        s^{-2}\Phi_s(F)=\bigg\|g*D_sQ+2\sum_{t\in Z_1(F)}|F'(t)|T_tD_sQ\bigg\|_{L^1}.
    \end{equation*}
    By the cancellation of $Q$,
    \[\|g*D_sQ\|_{L^1}\leq\int_\R |Q(u)|\|T_{su}g-g\|_{L^1}\dd u.\]
    The right-hand side tends to zero as $s\downarrow0$ by continuity of translations in $L^1$ and dominated convergence, with majorant $2\|g\|_{L^1}|Q(u)|$.

    Fix a finite subset $E\subset Z_1(F)$. For a compactly supported $P\in L^1(\R)$, the translates $T_tD_sP$, $t\in E$, have pairwise disjoint supports for all sufficiently small $s$. The $L^1$ norm of their weighted sum is then $\|P\|_{L^1}\sum_{t\in E}|F'(t)|$. Replacing $P$ by $Q$ changes this norm by at most $\|P-Q\|_{L^1}\sum_{t\in E}|F'(t)|$, uniformly in $s$. Approximating $Q$ in $L^1$ by such $P$ therefore yields
    \begin{equation*}
        \lim_{s\downarrow0}\Big\|\sum_{t\in E}|F'(t)|T_tD_sQ\Big\|_{L^1}=\|Q\|_{L^1}\sum_{t\in E}|F'(t)|.
    \end{equation*}
    The contribution of the omitted zeros is bounded uniformly in $s$ by
    \[2\|Q\|_{L^1}\sum_{t\in Z_1(F)\setminus E}|F'(t)|,\]
    which tends to zero as $E$ exhausts $Z_1(F)$. The reverse triangle inequality, together with $\|g*D_sQ\|_{L^1}\to0$, now gives the asserted limit.
\end{proof}

\section{Generic behavior at depth two}
\label{sec:minimax-slope}

The convergence proof for bounded frequency rise only requires \cref{lem:scale-covariance,lem:bounded-frequency-rise-uniform}, whereas both discontinuity mechanisms rest on genericity arguments, which we collect in this section. To treat unbounded frequency rise, we construct a nonnegative input whose first wavelet response has a simple real zero (\cref{subsec:template}) and use translated and rescaled copies of this input as perturbations in a Baire category argument (\cref{subsec:baire}); in the simple-zero regime we show instead that the first wavelet responses are generically zero-free (\cref{subsec:zero-avoidance}).

\subsection{A template with a corner}\label{subsec:template}

The first ingredient is a nonnegative input whose first wavelet response has a corner in its modulus; by \cref{prop:zero-set-asymptotic}, such a corner forces a lower bound of order $s^2$ for the corresponding numerator.

\begin{lemma}\label{lem:positive-template}
    Let $\psi\in L^1(\R)$ be an analytic wavelet with real-valued Fourier transform and $\int_\R(1+t^2)|\psi(t)|\dd t<\infty$. There exists a nonnegative even function $g\in C_c^\infty(\R)$ such that $g*\psi$ has a simple zero at the origin. Moreover, there are $c_g>0$ and $s_g\in(0,1]$ such that
    \[ \Phi_s(g*\psi)\geq c_gs^2\qquad(0<s\leq s_g). \]
\end{lemma}

\begin{proof}
    The reality of $h$ implies $\overline{\psi(t)}=\psi(-t)$ for almost every $t$. On the real even test functions we define
    \begin{equation*}
        R(v)\coloneqq\int_\R v(t)\Rea\psi(t)\dd t,\qquad I(v)\coloneqq-\int_\R v'(t)\Ima\psi(t)\dd t.
    \end{equation*}
    Since $\wh{\Rea\psi}(\xi)=h(|\xi|)/2$ for $\xi\neq0$ and $\wh\psi(0)=0$, the even function $\Rea\psi\in L^1(\R)$ is nonzero and has zero integral, hence it is positive on a set of positive measure and negative on another such set. Testing against nonnegative smooth approximations of indicators of compact subsets of these sets, then symmetrizing and rescaling, we obtain nonnegative even test functions $\varphi_+,\varphi_-$ with $R(\varphi_+)=1$ and $R(\varphi_-)=-1$.

    Suppose now that $I$ vanished on every nonnegative even test function in $\ker R$. Applying this assumption to $\varphi_++\varphi_-$ we obtain $I(\varphi_+)=-I(\varphi_-)$, and we set $c\coloneqq I(\varphi_+)$. Applying the same assumption to $v+R(v)\varphi_-$ if $R(v)\geq0$, and to $v-R(v)\varphi_+$ otherwise, we infer that $I(v)=cR(v)$ for every nonnegative even test function $v$; since every real even test function is a difference of two nonnegative even test functions, this identity holds on the entire space.

    Both $(\Ima\psi)'$ and $\Rea\psi$ are even distributions, hence the identity $I=cR$ implies $(\Ima\psi)'=c\Rea\psi$, and taking Fourier transforms yields
    \[ (2\pi|\xi|-c)h(|\xi|)=0\qquad\text{almost everywhere}, \]
    which forces $h=0$ almost everywhere, contrary to $\psi\neq0$. As a result, there exists a nonnegative even $g\in C_c^\infty(\R)$ with $R(g)=0\neq I(g)$, and by parity we have
    \[ (g*\psi)(0)=0,\qquad(g*\psi)'(0)=\iu I(g)\neq0. \]

    Finally, since $(g*\psi)^{(j)}=g^{(j)}*\psi$ for $j\in\{0,1,2\}$, Young's inequality implies that $g*\psi\in W^{2,1}(\R)$. With $Q$ as in \cref{lem:numerator-upper} we have $Q''=\psi\neq0$, hence the simple zero at the origin and \cref{prop:zero-set-asymptotic} yield a positive limit for $s^{-2}\Phi_s(g*\psi)$ as $s\downarrow0$, which proves the lower bound.
\end{proof}

\subsection{Decoupling and residual unboundedness}\label{subsec:baire}

To insert such perturbations without affecting the contribution of the background input, we resort to the following decoupling property --- which can also be derived from \cite[Theorem 1]{BrezisLieb1983}, but here is proved directly by approximation with compactly supported functions.

\begin{lemma}\label{lem:translation-decoupling}
    For every $f,g,\varphi\in L^1(\R)$,
    \begin{equation*}
        \lim_{|y|\to\infty}\||f+T_yg|*\varphi\|_{L^1}=\||f|*\varphi\|_{L^1}+\||g|*\varphi\|_{L^1}.
    \end{equation*}
\end{lemma}

\begin{proof}
    If $f,g,\varphi$ are compactly supported and $|y|$ is sufficiently large, then the supports of $f$ and $T_yg$ are disjoint, as are those of $|f|*\varphi$ and $T_y(|g|*\varphi)$, hence the norm on the left equals the sum on the right for all such $y$. The general case follows by approximation in $L^1$, since the reverse triangle inequality and Young's inequality bound the approximation errors uniformly in $y$.
\end{proof}

The Baire category argument is related to the one in \cite[Proposition 2.3]{FuehrGetter2025}, where the residual energy is studied as depth increases for inputs in $L^2(\R^d)$; here we vary the path at fixed depth. The perturbation associated with a path $(\varepsilon_n,\kappa_n)$ is chosen so that its dilation by $D_{\varepsilon_n}$ is $aT_yg$, where $a>0$, $y\in\R$ and $g$ is as in \cref{lem:positive-template}, making its $L^1$ norm $a\|g\|_{L^1}$ independent of $n$ and $y$. As $|y|\to\infty$, \cref{lem:translation-decoupling} shows that the perturbed coefficient tends to the background coefficient plus $a\Phi_s(g*\psi)/\Phi_s(\psi)$, with $s=\varepsilon_n/\kappa_n$. Whenever this quotient is unbounded along the sequence, which under \textnormal{(R)} follows from \cref{lem:positive-template,lem:second-order-little-o} as $s\downarrow0$, arbitrarily small perturbations of every input produce arbitrarily large coefficients, and Baire's theorem yields a residual set of inputs with unbounded coefficients.

\begin{proposition}\label{prop:residual-amplification}
    Let $\psi\in L^1(\R)$ be an analytic wavelet with real-valued Fourier transform such that $h\neq0$ almost everywhere on $(0,\infty)$ and $\int_\R(1+t^2)|\psi(t)|\dd t<\infty$, and let $g$ be as in \cref{lem:positive-template}. Let $(\varepsilon_n)_{n\in\N}$ and $(\kappa_n)_{n\in\N}$ be sequences in $(0,1]$ and $(0,\infty)$, respectively. If
    \begin{equation*}
        \limsup_{n\to\infty}\frac{\Phi_{\varepsilon_n/\kappa_n}(g*\psi)}{\Phi_{\varepsilon_n/\kappa_n}(\psi)}=\infty,
    \end{equation*}
    then, for each $\K\in\{\R,\C\}$, the set
    \begin{equation*}
        \mathcal G_{\K}\coloneqq\left\{f\in L^1(\R;\K):\limsup_{n\to\infty}Sf((\varepsilon_n,\kappa_n))=\infty\right\}
    \end{equation*}
    is a dense $G_\delta$ in $L^1(\R;\K)$.
\end{proposition}

\begin{proof}
    Fix $\K\in\{\R,\C\}$. Since $\Phi_s(\psi)>0$ for every $s>0$ by \cref{lem:bounded-frequency-rise-uniform}, the estimate \eqref{eq:path-L1-Lipschitz} implies that for all positive integers $k,m$ the sets
    \begin{equation*}
        \mathcal U^{\K}_{k,m}\coloneqq\bigcup_{n\geq m}\left\{f\in L^1(\R;\K):Sf((\varepsilon_n,\kappa_n))>k\right\},\qquad k,m\geq1,
    \end{equation*}
    are open in $L^1(\R;\K)$; moreover, $\mathcal G_{\K}=\bigcap_{k,m\geq1}\mathcal U^{\K}_{k,m}$.

    To prove density, fix $k,m\geq1$, $f_0\in L^1(\R;\K)$ and $\delta>0$, and choose $a>0$ such that $a\|g\|_{L^1}<\delta$. By assumption there exists $n\geq m$ such that, with $s\coloneqq\varepsilon_n/\kappa_n$,
    \[ a\Phi_s(g*\psi)>2k\Phi_s(\psi). \]
    The perturbations $b_y(x)\coloneqq a\varepsilon_ng(\varepsilon_nx-y)$, with $y\in\R$, are real and satisfy $\|b_y\|_{L^1}=a\|g\|_{L^1}<\delta$ and $D_{\varepsilon_n}b_y=aT_yg$, so they are admissible for either choice of $\K$. Applying \cref{lem:translation-decoupling} with kernel $D_s\psi$ and using \eqref{eq:scale-covariance} we obtain
    \begin{equation*}
        \lim_{|y|\to\infty}S(f_0+b_y)((\varepsilon_n,\kappa_n))=Sf_0((\varepsilon_n,\kappa_n))+a\frac{\Phi_s(g*\psi)}{\Phi_s(\psi)}>2k,
    \end{equation*}
    hence $f_0+b_y\in\mathcal U^{\K}_{k,m}$ for sufficiently large $|y|$. Each $\mathcal U^{\K}_{k,m}$ is therefore dense, and Baire's theorem completes the proof.
\end{proof}

The preceding argument is related to nonlinear condensation principles, which produce inputs with unbounded responses for suitable families of bounded homogeneous operators; see \cite{Hardtke2013}. Since the perturbations $b_y$ are nonnegative and smooth whenever $g$ is, the same density argument applies in smaller spaces of inputs.

\begin{remark}[Nonnegative, Sobolev, and square-integrable inputs]\label{rem:amplification-spaces}
    Let $L^1_+(\R)$ be the closed cone of nonnegative functions in $L^1(\R;\R)$, let $W^{\infty,1}(\R)\coloneqq\bigcap_{r\in\Nzero}W^{r,1}(\R)$ carry the topology induced by the norms $\|\cdot\|_{W^{r,1}}$, and let $X\coloneqq L^1(\R;\R)\cap L^2(\R;\R)$ carry the norm $\|f\|_X\coloneqq\|f\|_{L^1}+\|f\|_{L^2}$. Under the assumptions of \cref{prop:residual-amplification}, the intersection of $\mathcal G_\R$ with each of the complete metric spaces
    \begin{equation*}
        L^1_+(\R),\qquad W^{\infty,1}_+(\R)\coloneqq W^{\infty,1}(\R)\cap L^1_+(\R),\qquad X,\qquad X_+\coloneqq X\cap L^1_+(\R)
    \end{equation*}
    is a dense $G_\delta$ in that space, and $W^{\infty,1}_+(\R)\subset X_+$ because $W^{1,1}(\R)\subset L^\infty(\R)$. Indeed, the sets $\mathcal U^{\R}_{k,m}$ remain relatively open, the perturbations $b_y$ preserve nonnegativity, and, since $\varepsilon_n\leq1$,
    \begin{equation*}
        \|b_y\|_{W^{r,1}}=a\sum_{j=0}^r\varepsilon_n^j\|g^{(j)}\|_{L^1}\leq a\|g\|_{W^{r,1}}\quad(r\in\Nzero),\qquad \|b_y\|_X=a\|g\|_{L^1}+a\varepsilon_n^{1/2}\|g\|_{L^2}\leq a\|g\|_X.
    \end{equation*}
    A basic neighborhood in $W^{\infty,1}(\R)$ restricts only finitely many of these norms, so choosing $a$ sufficiently small makes the density argument of \cref{prop:residual-amplification} work in each space. Each of the four spaces is complete, being the Banach space $X$, the closed cone $X_+$ in it, or a closed cone in the Banach space $L^1(\R;\R)$ or the Fr\'echet space $W^{\infty,1}(\R)$, so Baire's theorem yields the assertion.
\end{remark}

\subsection{Generic zero avoidance}\label{subsec:zero-avoidance}

In the simple-zero regime the Dirac normalizer is of exact order $s^2$, and the template of \cref{lem:positive-template} no longer produces large coefficients. The discontinuity mechanism then rests on first wavelet responses without real zeros, whose numerators are $o(s^2)$ by \cref{prop:zero-set-asymptotic}, and the following lemma shows that this is the generic situation. At each point it suffices to find two real perturbations whose first wavelet responses at that point span $\C$ over $\R$. By continuity and compactness, finitely many perturbations then suffice on any compact interval. No real analyticity of $\psi$ is needed. The density step is an elementary instance of the parametric transversality theorem \cite{Hirsch1976}, which we verify directly in the form needed here.

\begin{lemma}\label{lem:generic-zero-free}
    Let $\psi\in W^{2,1}(\R)$ be an analytic wavelet. For every countable $E\subset(0,\infty)$, the set of $f\in L^1(\R;\R)$ such that $D_\varepsilon f*\psi$ has no real zeros for every $\varepsilon\in E$ is a dense $G_\delta$ subset of $L^1(\R;\R)$. The same assertion holds in the closed cone $\mathcal S_+(\R)$ of nonnegative real Schwartz functions, endowed with its relative Schwartz topology.
\end{lemma}

\begin{proof}
    Fix $\varepsilon>0$ and write $\mathcal A_\varepsilon f\coloneqq D_\varepsilon f*\psi$. Since $\psi\in W^{2,1}(\R)$, its continuously differentiable representative and its first derivative are bounded. Differentiation under the integral sign and Young's inequality applied to $\psi$ and $\psi'$ show that $\mathcal A_\varepsilon$ maps $L^1(\R)$ continuously into the space of bounded continuously differentiable functions with bounded derivative.

    For each $t\in\R$, we claim that the values $\mathcal A_\varepsilon\varphi(t)$, with $\varphi$ ranging over the nonnegative functions in $C_c^\infty(\R)$, span $\C$ over $\R$. Otherwise, for some $t$ there would exist $\omega\in\C$ with $|\omega|=1$ such that $\Ima(\overline\omega\mathcal A_\varepsilon\varphi(t))=0$ for all such $\varphi$. By continuity of $\psi$, taking nonnegative approximations to a unit point mass at $(t-u)/\varepsilon$ then yields $\Ima(\overline\omega\psi(u))=0$ for every $u\in\R$. The nonzero function $\overline\omega\psi$ would therefore be real-valued with one-sided Fourier support, contradicting the Hermitian symmetry of the Fourier transform.

    Fix $M\in\N$. At each point of $[-M,M]$, two of the responses above are linearly independent over $\R$ and remain so in a neighborhood. By compactness, we can thus choose finitely many nonnegative test functions $\varphi_1,\ldots,\varphi_r\in C_c^\infty(\R)$ whose responses span $\C$ over $\R$ at every point of an open interval $W\supset[-M,M]$. Given $f\in L^1(\R;\R)$ and $\delta>0$, define the $C^1$ map
    \begin{equation*}
        H:W\times(0,\delta)^r\to\C, \quad H(t,a)\coloneqq\mathcal A_\varepsilon f(t)+\sum_{j=1}^r a_j\mathcal A_\varepsilon\varphi_j(t).
    \end{equation*}
    The derivative with respect to $a$ is onto $\C\simeq\R^2$ at every point, so the implicit function theorem shows that $H^{-1}(0)$, if nonempty, is a $C^1$ submanifold of dimension $r-1$, which can be covered by countably many coordinate charts. In each chart its projection to $\R^r$ is represented by a locally Lipschitz map from an open subset of $\R^{r-1}$, so the projection has $r$-dimensional Lebesgue measure zero.

    We may therefore choose $a\in(0,\delta)^r$ such that $H(t,a)\neq0$ for every $t\in[-M,M]$. The response to the perturbed input $f+\sum_{j=1}^r a_j\varphi_j$ then has positive minimum modulus on $[-M,M]$. Since the test functions are fixed and $\delta$ is arbitrary, the perturbation can be made arbitrarily small in $L^1$, which proves density of
    \begin{equation*}
        \mathcal O_{\varepsilon,M}\coloneqq\{f\in L^1(\R;\R):\min_{|t|\leq M}|\mathcal A_\varepsilon f(t)|>0\}.
    \end{equation*}
    This set is open by the bound $\|\mathcal A_\varepsilon f\|_{L^\infty}\leq\|\psi\|_{L^\infty}\|f\|_{L^1}$. The first claim follows from Baire's theorem by intersecting over $M\in\N$ and $\varepsilon\in E$.

    In the Schwartz cone, each $\mathcal O_{\varepsilon,M}\cap\mathcal S_+(\R)$ is relatively open by the continuous embedding of $\mathcal S(\R;\R)$ into $L^1(\R;\R)$. The same perturbations preserve nonnegativity and can be made arbitrarily small in any prescribed finite family of Schwartz seminorms, so these sets are also dense. Since $\mathcal S_+(\R)$ is closed in the Fr\'echet space $\mathcal S(\R;\R)$, the same Baire category argument proves the second claim.
\end{proof}

\section{Proofs of the main results}
\label{sec:proofs}

We now prove the results stated in \cref{sec:introduction}, following the order of appearance. 

\subsection{The frequency-rise dichotomy}\label{subsec:proofs-rise}

Part (i) of \cref{thm:bruna-iff} follows from the scale reduction and the lower bound for the normalizer, while part (ii) combines the template of \cref{lem:positive-template} with the residual argument of \cref{subsec:baire}.

\begin{proof}[Proof of \cref{thm:bruna-iff}]
    Throughout the proof we write $s_n\coloneqq\varepsilon_n/\kappa_n$ for the relative scales of the paths. To prove (i), fix $f\in L^1(\R)$, then set $M\coloneqq\int_\R f$ and choose $B\geq1$ such that $s_n\geq B^{-1}$ for every $n$. Since $\Phi_{s_n}(M\psi)=|M|\Phi_{s_n}(\psi)$, \cref{lem:scale-covariance,lem:bounded-frequency-rise-uniform} imply
    \begin{equation*}
        \big|Sf((\varepsilon_n,\kappa_n))-|M|\big|\leq\frac{\|\psi\|_{L^1}}{d_B}\|D_{\varepsilon_n}f*\psi-M\psi\|_{L^1}\longrightarrow0.
    \end{equation*}

    As for (ii), we may discard finitely many terms so that $\varepsilon_n\leq1$ for all remaining $n$. Since $\kappa_n/\varepsilon_n$ is unbounded, there is a subsequence along which $s_{n_j}\to0$; the lower bound of \cref{lem:positive-template} and \cref{lem:second-order-little-o} then yield, for the function $g$ of the former lemma and all sufficiently large $j$,
    \begin{equation*}
        \frac{\Phi_{s_{n_j}}(g*\psi)}{\Phi_{s_{n_j}}(\psi)}\geq\frac{c_gs_{n_j}^2}{\Phi_{s_{n_j}}(\psi)}\longrightarrow\infty.
    \end{equation*}
    Thus, \cref{prop:residual-amplification} yields the dense $G_\delta$ sets asserted in (ii).
\end{proof}

For tight pairs, the unboundedness in part (ii) carries over to the completed transform by \cref{lem:root-value}.

\begin{proof}[Proof of \cref{cor:local-unbounded}]
    By \cref{thm:bruna-iff}(ii), applied to the paths $q_n\coloneqq(2^{-n},1)$, the set $\mathcal G$ of real integrable inputs satisfying $\limsup_{n\to\infty}Sf(q_n)=\infty$ is a dense $G_\delta$ in $L^1(\R;\R)$. For every $f\in\mathcal G$, \cref{lem:root-value} yields
    \begin{equation*}
        \Sbar f(q_n)=Sf(q_n),\qquad d(q_n,\emptyword)=2^{-n}\|\chi\|_{L^2}^2\longrightarrow0.
    \end{equation*}
    It follows that $\Sbar f$ is unbounded on every neighborhood of $\emptyword$, and since $\Sbar f(\emptyword)=|\int_\R f|$ is finite, $\Sbar f$ is discontinuous there. Finally, the proof of \cref{thm:bruna-iff}(ii) shows that the hypothesis of \cref{prop:residual-amplification} holds along $(q_n)$. Hence \cref{rem:amplification-spaces} implies that $\mathcal G\cap W^{\infty,1}_+(\R)$ is a dense $G_\delta$ in $W^{\infty,1}_+(\R)$ with its relative Sobolev topology.
\end{proof}

For any prescribed countable family of sequences as in \cref{thm:bruna-iff}(ii), the intersection of the corresponding sets of inputs with unbounded coefficients is a dense $G_\delta$ in $L^1(\R)$. The same countable intersection argument applies in the real subspace and in each of the spaces listed in \cref{rem:amplification-spaces}; in particular, one may take the family of sequences $(2^{-n},\kappa)_{n\in\N}$ indexed by $\kappa\in\Lambda$. On the other hand, no single residual set can serve all sequences with unbounded rise, since every fixed input admits such a sequence along which its coefficients converge.

\begin{remark}[An input-dependent convergent path]\label{rem:input-dependent}
    Assume \textnormal{(N)} and let $f\in L^1(\R)$. There are dyadic frequencies $\varepsilon_k,\kappa_k>0$ with $\varepsilon_k\to0$ and $\kappa_k/\varepsilon_k=2^k\to\infty$ such that
    \[ Sf((\varepsilon_k,\kappa_k))\longrightarrow\Big|\int_\R f(t)\dd t\Big|. \]
    Indeed, for each integer $k\geq1$, part (i) of \cref{thm:bruna-iff} yields convergence of $Sf((\varepsilon,2^k\varepsilon))$ to $|\int_\R f|$ as $\varepsilon\downarrow0$ through dyadic values. Choose a dyadic $\varepsilon_k\leq2^{-k}$ for which the discrepancy is less than $1/k$, and set $\kappa_k\coloneqq2^k\varepsilon_k$. These paths depend on $f$, which is consistent with the residual assertion of \cref{thm:bruna-iff}(ii) for each prescribed sequence. If $(\psi,\chi)$ is tight with $\chi\in L^2(\R)$, they approach $\emptyword$ by \cref{lem:root-value}.
\end{remark}

\subsection{Simple real zeros and universal discontinuity}\label{subsec:proofs-zeros}

A simple real zero of $\psi$ makes the Dirac normalizer of exact order $s^2$, which matches the upper bound of \cref{lem:numerator-upper} for the numerators.

\begin{proof}[Proof of \cref{prop:zero-cap}]
    Let $Q$ be as in \cref{lem:numerator-upper}. Since $Q''=\psi\neq0$ and $t_0$ is a simple real zero of $\psi$, \cref{prop:zero-set-asymptotic} with $F=\psi$ yields a positive limit for $s^{-2}\Phi_s(\psi)$ as $s\downarrow0$, hence there are $c>0$ and $s_0\in(0,1]$ such that
    \[ \Phi_s(\psi)\geq cs^2\qquad(0<s\leq s_0). \]

    Fix now $f\in L^1(\R)$ and $\varepsilon,\kappa>0$, and set $s\coloneqq\varepsilon/\kappa$. Since $\psi\in W^{2,1}(\R)$, the convolution $D_\varepsilon f*\psi$ belongs to the same space and has second derivative $D_\varepsilon f*\psi''$. If $s\leq s_0$, the lower bound just obtained and \cref{lem:scale-covariance,lem:numerator-upper} yield
    \begin{equation*}
        Sf((\varepsilon,\kappa))\leq\frac{2\|Q\|_{L^1}}{c}\|D_\varepsilon f*\psi''\|_{L^1}\leq\frac{2\|Q\|_{L^1}\|\psi''\|_{L^1}}{c}\|f\|_{L^1},
    \end{equation*}
    where the last step follows from Young's inequality. If $s\geq s_0$, the same inequality bounds the numerator by $\|\psi\|_{L^1}^2\|f\|_{L^1}$, while \cref{lem:bounded-frequency-rise-uniform} ensures that $\Phi_s(\psi)\geq d_{1/s_0}$, which gives
    \begin{equation*}
        Sf((\varepsilon,\kappa))\leq\frac{\|\psi\|_{L^1}^2}{d_{1/s_0}}\|f\|_{L^1}.
    \end{equation*}
    Both constants are independent of $f$, $\varepsilon$ and $\kappa$, as claimed.
\end{proof}

The dichotomy governed by simple real zeros now follows by combining this bound with \cref{thm:bruna-iff}.

\begin{proof}[Proof of \cref{cor:zero-set-dichotomy}]
    Applying \cref{prop:zero-set-asymptotic} with $F=\psi$ we see that condition \textnormal{(R)} holds precisely when $\psi$ has no simple real zero. If a simple zero exists, (i) follows from \cref{prop:zero-cap}; otherwise, (ii) follows from \cref{thm:bruna-iff}(ii). Since $Q''=\psi\neq0$, the primitive $Q$ in the asymptotic formula is nonzero, hence the formula yields a positive quadratic leading term for $\Phi_s(\psi)$ exactly in case (i).
\end{proof}

We are now in a position to prove the universal discontinuity theorem, which combines the generic unboundedness of \cref{cor:local-unbounded} with the zero avoidance of \cref{lem:generic-zero-free}.

\begin{proof}[Proof of \cref{thm:universal}]
    Suppose first that $\psi$ has no simple real zero. Then \textnormal{(R)} holds by \cref{cor:zero-set-dichotomy}. Choose $\kappa_n=1$ and let $\mathcal G$ be the set of real integrable inputs for which $\limsup_{n\to\infty}Sf(p_n)=\infty$. By \cref{thm:bruna-iff}(ii) and \cref{rem:amplification-spaces}, as in the proof of \cref{cor:local-unbounded}, $\mathcal G$ and $\mathcal G\cap W^{\infty,1}_+(\R)$ are dense $G_\delta$ sets in their respective topologies. Since $p_n\to\emptyword$ and $\Sbar f(p_n)=Sf(p_n)$ by \cref{lem:root-value}, this proves the assertion in this case.

    Suppose next that $\psi$ has a simple real zero, and set $\varepsilon_n=2^{-n}$. For $f\in L^1(\R;\R)$ and $n\in\N$, set $F_{n,f}\coloneqq D_{\varepsilon_n}f*\psi$. Let $\mathcal Z$ be the set of all $f\in L^1(\R;\R)$ for which $F_{n,f}$ has no real zeros for every $n\in\N$. By \cref{lem:generic-zero-free} with $E=\{\varepsilon_n:n\in\N\}$, the set $\mathcal Z$ is a dense $G_\delta$ in $L^1(\R;\R)$. The second assertion of the lemma shows that $\mathcal Z\cap\mathcal S_+(\R)$ is dense in $\mathcal S_+(\R)$ in the Schwartz topology, which is stronger than the topology induced by the Sobolev norms. Moreover, $\mathcal S_+(\R)$ is dense in $W^{\infty,1}_+(\R)$. Indeed, for $f\in W^{\infty,1}_+(\R)$ and a nonnegative $\vartheta\in C_c^\infty(\R)$ equal to one near the origin, the functions $\vartheta(\cdot/R)f$ belong to $\mathcal S_+(\R)$ and converge to $f$ in every $W^{r,1}(\R)$ as $R\to\infty$ by the Leibniz rule and dominated convergence. Since both input spaces are separable, we may choose a countable family $(f_j)_{j\geq1}$ in $\mathcal Z$ that is dense in $L^1(\R;\R)$ and whose members in $\mathcal S_+(\R)$ are dense in $W^{\infty,1}_+(\R)$. 
        
    For each fixed pair $(n,j)$, the function $F_{n,f_j}$ belongs to $W^{2,1}(\R)$ because $\psi$ does, and it has no real zeros since $f_j\in\mathcal Z$. Hence \cref{prop:zero-set-asymptotic} gives $\Phi_s(F_{n,f_j})=o(s^2)$ as $s\downarrow0$. On the other hand, the simple real zero of $\psi$ gives $\lim_{s\downarrow0}s^{-2}\Phi_s(\psi)>0$ by the same proposition. For each $n$, applying \cref{lem:scale-covariance} and these limits to the finitely many inputs $f_1,\ldots,f_n$ allows us to choose a dyadic $\kappa_n$ sufficiently large that
    \[ Sf_j((\varepsilon_n,\kappa_n))<n^{-1}\qquad(1\leq j\leq n). \]
    Let us set $p_n\coloneqq(\varepsilon_n,\kappa_n)$ and, for $k,m\in\N$,
    \[ \mathcal V_{k,m}\coloneqq\bigcup_{n\geq m}\{f\in L^1(\R;\R):Sf(p_n)<k^{-1}\}. \]
    Each $\mathcal V_{k,m}$ is open by \eqref{eq:path-L1-Lipschitz} and contains every $f_j$, as is seen by taking $n\geq\max\{j,k,m\}$. Thus $\mathcal V_{k,m}$ is dense in $L^1(\R;\R)$, and its intersection with $W^{\infty,1}_+(\R)$ is relatively open and dense in that cone. By Baire's theorem, $\mathcal V\coloneqq\bigcap_{k,m\geq1}\mathcal V_{k,m}$ and its intersection with $W^{\infty,1}_+(\R)$ are dense $G_\delta$ sets in their respective topologies. On $\mathcal V$ we have $\liminf_{n\to\infty}Sf(p_n)=0$. The condition $\int_\R f\neq0$ defines an open dense set in both spaces, since in the nonnegative cone it excludes only the zero input. Let $\mathcal G$ be the set of $f\in\mathcal V$ satisfying this condition. By \cref{lem:root-value}, $p_n\to\emptyword$ and $\Sbar f(p_n)=Sf(p_n)$, while $\Sbar f(\emptyword)=|\int_\R f|>0$ for every $f\in\mathcal G$. Thus $\Sbar f$ is discontinuous at $\emptyword$ for every $f\in\mathcal G$, and the bound on all depth-two coefficients follows from \cref{prop:zero-cap}.
\end{proof}

The worst-case amplification is controlled by the same two estimates that govern the numerators, namely the upper bound of \cref{lem:numerator-upper} and the template of \cref{lem:positive-template}.

\begin{proof}[Proof of \cref{prop:amplification}]
    By \eqref{eq:scale-covariance} and the fact that $D_\varepsilon$ is a surjective isometry of $L^1(\R)$ we have
    \begin{equation*}
        \mathfrak A_\psi(s)=\sup\left\{\frac{\Phi_s(v*\psi)}{\Phi_s(\psi)}:v\in L^1(\R),\ \|v\|_{L^1}\leq1\right\}.
    \end{equation*}
    For every $v\in L^1(\R)$ the convolution $v*\psi$ belongs to $W^{2,1}(\R)$ with $(v*\psi)''=v*\psi''$, hence \eqref{eq:numerator-upper}, where $Q$ is the function of \cref{lem:numerator-upper}, and Young's inequality yield 
    \[\Phi_s(v*\psi)\leq2s^2\|Q\|_{L^1}\|\psi''\|_{L^1}\|v\|_{L^1}\] 
    for every $s>0$, which proves the upper bound. The lower bound with $c=c_g/\|g\|_{L^1}$ and $s_0=s_g$ follows by testing the supremum with $g/\|g\|_{L^1}$ for $g$ as in \cref{lem:positive-template} and using the homogeneity of $\Phi_s$.

    Applying \cref{prop:zero-set-asymptotic} with $F=\psi$, we obtain
    \begin{equation*}
        \lim_{s\downarrow0}s^{-2}\Phi_s(\psi)=2\|Q\|_{L^1}\sum_{t\in Z_1(\psi)}|\psi'(t)|.
    \end{equation*}
    Since $Q''=\psi\neq0$, this limit is positive precisely when $\psi$ has a simple real zero. If the limit is positive, the upper bound gives the asserted limit superior and the boundedness of $\mathfrak A_\psi$ on some interval $(0,s_1]$ with $s_1\in(0,1]$, while for $s\geq s_1$ the Lipschitz estimate in \cref{lem:scale-covariance} and \cref{lem:bounded-frequency-rise-uniform} yield $\mathfrak A_\psi(s)\leq\|\psi\|_{L^1}^2/d_{1/s_1}$. If the limit is zero, the lower bound shows that $\mathfrak A_\psi$ is unbounded.
\end{proof}

We close this subsection by identifying the property of $\psi$ that is actually used in place of \textnormal{(M)} in the preceding proofs.

\begin{remark}[A primitive condition replacing (M)]\label{rem:primitive}
    Let $\psi\in L^1(\R)$ be an analytic wavelet with real-valued Fourier transform, and suppose that $\psi=Q''$ in the sense of distributions for some $Q\in L^1(\R)$. Then $\int_\R Q=0$, and the conclusions of \cref{thm:bruna-iff}(ii), \cref{cor:local-unbounded}, \cref{prop:zero-cap}, and \cref{thm:universal} remain valid when \textnormal{(M)} is replaced by this condition. By \cref{lem:numerator-upper}, the condition holds under \textnormal{(M)}.

    Indeed, $\wh Q$ is continuous with $\wh\psi(\xi)=(2\pi\iu\xi)^2\wh Q(\xi)$ for $\xi\neq0$, so $\wh Q$ vanishes on $(-\infty,0)$ and $\int_\R Q=\wh Q(0)=0$. Given this primitive, the convolution identity from \cref{lem:numerator-upper} yields \eqref{eq:numerator-upper}, and the proof of \cref{prop:zero-set-asymptotic} applies under the weaker hypothesis. The construction of a nonnegative even $g\in C_c^\infty(\R)$ for which $g*\psi$ has a simple zero at the origin uses only analyticity of the wavelet and reality of its Fourier transform. The lower bound in \cref{lem:positive-template} then follows from the same small-scale asymptotic. Under \textnormal{(R)}, the second assertion of \cref{lem:second-order-little-o} follows from $\Phi_s(\psi)=s^2\bigl\|\,|\psi|''*D_sQ\bigr\|_{L^1}$ and the cancellation estimate in the proof of \cref{prop:zero-set-asymptotic}. These are the estimates used in the stated results.
\end{remark}

\subsection{Wavelets with a simple real zero}\label{subsec:examples}

We now discuss the examples of wavelets with a simple real zero mentioned in \cref{sec:introduction}, starting from the explicit wavelet $\psi_m$, which is not tight.

\begin{remark}[An explicit wavelet with a simple real zero]\label{rem:explicit-zero}
    For an integer $m\geq4$, the wavelet $\psi_m$ defined by $\wh{\psi_m}(\xi)\coloneqq\one_{(0,\infty)}(\xi)\xi^{m-1}(\xi-m)\e^{-\xi}$ is given by
    \[ \psi_m(t)=\frac{2\pi\iu\,m!\,t}{(1-2\pi\iu t)^{m+1}},\qquad|\psi_m(t)|=\frac{2\pi\,m!\,|t|}{(1+4\pi^2t^2)^{(m+1)/2}}. \]
    It belongs to $W^{2,1}(\R)$ and satisfies the assumptions of \cref{prop:zero-cap}, its only real zero being the simple zero at the origin, where $|\psi_m'(0)|=2\pi\,m!$. Since $|\wh{\psi_m}(2)|\geq16\e^{-2}>\sqrt2$, the first identity in \eqref{eq:LP} fails, so this example concerns only the depth-two coefficients $Sf$ and not the completed transform. A dyadic normalization of a profile of the same type yields a tight pair (\cref{prop:tight-zero}).

    Even without tightness, bounded coefficients converging to a value different from $|\int_\R f|$ can be exhibited explicitly. Consider the Gaussian $f(t)\coloneqq\pi^{-1/2}\e^{-t^2}$ with unit integral, vanishing first moment and second moment $1/2$; the functions $F_\varepsilon\coloneqq D_\varepsilon f*\psi_m$ have no real zeros for all sufficiently small $\varepsilon>0$. \Cref{prop:zero-set-asymptotic} then gives $\Phi_s(F_\varepsilon)=o(s^2)$ as $s\downarrow0$ for each such $\varepsilon$, whereas $s^{-2}\Phi_s(\psi_m)$ has a positive limit by the same proposition. By \eqref{eq:scale-covariance}, dyadic $\kappa_n$ can therefore be chosen with $Sf((2^{-n},\kappa_n))\to0$, although $|\int_\R f|=1$.

    To see that $F_\varepsilon$ has no real zeros, note that $\Rea\psi_m(x)=-4\pi^2(m+1)m!\,x^2+O(x^4)$ as $x\to0$, so there are $\delta\in(0,1]$ and $a>0$ with $\Rea\psi_m(x)\leq-ax^2$ for $|x|\leq2\delta$. Splitting the integral for $F_\varepsilon$ at $|\varepsilon u|=\delta$ yields, for $|t|\leq\delta$,
    \[ \Rea F_\varepsilon(t)\leq-a\int_{|\varepsilon u|\leq\delta}f(u)(t-\varepsilon u)^2\dd u+\|\psi_m\|_{L^\infty}\int_{|u|>\delta/\varepsilon}f(u)\dd u, \]
    where, for small $\varepsilon$, the first integral is at least $(t^2+\varepsilon^2/2)/2$ uniformly in $|t|\leq\delta$ and the second term is at most $\|\psi_m\|_{L^\infty}\e^{-\delta^2/\varepsilon^2}$, and thus $\Rea F_\varepsilon<0$ on $[-\delta,\delta]$.

    Away from the origin, $|\psi_m(t)|\geq c(1+|t|)^{-m}$ for $|t|\geq\delta$ and some $c>0$. Splitting the integral for $F_\varepsilon-\psi_m$ at $|\varepsilon u|=(1+|t|)/2$, and using the mean value theorem with $|\psi_m'(x)|\lesssim(1+|x|)^{-m-1}$ on the first part and $(1+|t|)^m\leq(2\varepsilon|u|)^m$ on the second, we obtain
    \[ \sup_{t\in\R}(1+|t|)^m|F_\varepsilon(t)-\psi_m(t)|\lesssim_m\varepsilon\int_\R|u|f(u)\dd u+\varepsilon^m\int_\R|u|^mf(u)\dd u\longrightarrow0, \]
    which excludes zeros of $F_\varepsilon$ with $|t|\geq\delta$ for all sufficiently small $\varepsilon$.
\end{remark}

The bounded regime of \cref{thm:universal} indeed occurs for tight pairs, as the following construction shows.

\begin{proposition}\label{prop:tight-zero}
    There exist an analytic wavelet $\psi\in W^{2,1}(\R)$ and a real even low-pass filter $\chi\in L^1(\R)\cap L^2(\R)$ forming a tight pair, such that $\wh\psi$ is real-valued, \textnormal{(N)} and \textnormal{(M)} hold, and $\psi(0)=0$ while $\psi'(0)\neq0$.
\end{proposition}

\begin{proof}
    For $a\geq0$ and $\xi>0$, set
    \begin{equation*}
        g_a(\xi)\coloneqq\xi^4(\xi-a)\e^{-\xi},\qquad S_a(\xi)\coloneqq\sum_{j\in\Z}g_a(2^j\xi)^2,\qquad h_a\coloneqq\sqrt{2}\,g_aS_a^{-1/2}.
    \end{equation*}
    The series for $S_a$ and its termwise derivatives converge locally uniformly in $(a,\xi)$ since $g_a^2$ vanishes to order at least eight at the origin and decays exponentially at infinity. Each dyadic orbit contains at most one zero of $g_a$, so $S_a>0$. By continuity on $[0,A]\times[1,2]$ and the identity $S_a(2\xi)=S_a(\xi)$, the function $S_a$ is bounded above and away from zero on $[0,A]\times(0,\infty)$ for each $A>0$. The normalized profile thus satisfies
    \[\frac12\sum_{j\in\Z}h_a(2^j\xi)^2=1\qquad(\xi>0).\]

    We choose $a$ so that $I(a)\coloneqq\int_0^\infty h_a(\xi)\dd\xi$ vanishes. If $a\geq4$, each dyadic orbit contains a point $x\in[1,2]$ with $|g_a(x)|\geq a\e^{-2}/2$, hence $S_a(\xi)\geq a^2\e^{-4}/4$ for all $\xi>0$. Combining this estimate with the lower bound for $S_a$ on $[0,4]\times(0,\infty)$, we obtain
    \[|h_a(\xi)|\lesssim\xi^4(1+\xi)\e^{-\xi}\qquad(a\geq0,\ \xi>0).\]
    Dominated convergence thus implies that $I$ is continuous, and $I(0)>0$ since $g_0$ is positive on $(0,\infty)$.

    To determine the sign for large $a$, set $p(\xi)\coloneqq\xi^4\e^{-\xi}$. As $a\to\infty$, the profile $g_a/a$ converges pointwise to $-p$ and is bounded in absolute value by $(1+\xi)p(\xi)$ for $a\geq4$. This majorant is square summable on each dyadic orbit, so dominated convergence in the sum for $S_a/a^2$ yields
    \begin{equation*}
        h_a(\xi)\longrightarrow-\sqrt{2}\,p(\xi)\left(\sum_{j\in\Z}p(2^j\xi)^2\right)^{-1/2}\qquad(\xi>0).
    \end{equation*}
    The limit is strictly negative on $(0,\infty)$, so dominated convergence in the integral for $I$ implies $\lim_{a\to\infty}I(a)<0$. By continuity there exists $a_*>0$ with $I(a_*)=0$.

    Set $h\coloneqq h_{a_*}$ and $S\coloneqq S_{a_*}$, and let $\psi$ be the inverse Fourier transform of $h\one_{(0,\infty)}$. The function $\xi^k(S^{-1/2})^{(k)}(\xi)$ is dyadically invariant and continuous on $[1,2]$, so $(S^{-1/2})^{(k)}(\xi)=O(\xi^{-k})$. By the Leibniz rule, for each $j\in\{0,1,2\}$ the weighted profile $q_j(\xi)\coloneqq\xi^jh(\xi)$ satisfies
    \[q_j^{(k)}(\xi)=O(\xi^{4+j-k})\qquad(\xi\downarrow0,\ 0\leq k\leq4),\]
    and these derivatives decay exponentially at infinity. In particular, $q_j,q_j^{(4)}\in L^1(0,\infty)$ and the derivatives through order three tend to zero at both endpoints. Differentiating the inverse Fourier integral and integrating by parts four times, we find that
    \[\psi^{(j)}(t)=O((1+|t|)^{-4})\qquad(j\in\{0,1,2\}),\]
    which proves $\psi\in W^{2,1}(\R)$ and \textnormal{(M)}. The Fourier transform of $\psi$ is real-valued, vanishes on $(-\infty,0]$ and has $a_*$ as its only positive zero, so $\psi$ is an analytic wavelet satisfying \textnormal{(N)}. Finally, $\psi(0)=I(a_*)=0$, so we can subtract $a_*$ from the frequency factor in the integral for $\psi'(0)$ to obtain
    \begin{equation*}
        \psi'(0)=2\pi\iu\int_0^\infty(\xi-a_*)h(\xi)\dd\xi=2\sqrt{2}\,\pi\iu\int_0^\infty\frac{\xi^4(\xi-a_*)^2\e^{-\xi}}{S(\xi)^{1/2}}\dd\xi\neq0.
    \end{equation*}

    For the low-pass filter, set
    \begin{equation*}
        F(\xi)\coloneqq\frac12\sum_{k=0}^\infty h(2^k\xi)^2\quad(\xi>0),\qquad \wh\chi(\xi)\coloneqq F(|\xi|)^{1/2}\quad(\xi\neq0),
    \end{equation*}
    and define $\wh\chi(0)\coloneqq1$. The defining series for $F$ can be differentiated termwise on $(0,\infty)$ by the exponential decay of the derivatives of $h^2$. Moreover, $F>0$ since at most one term in the series vanishes. To examine the behavior at zero, we use the first identity in \eqref{eq:LP} to write
    \[F(\xi)=1-\frac12\sum_{k=1}^\infty h(2^{-k}\xi)^2.\]
    Since $(h^2)^{(m)}(x)=O(x^{8-m})$ as $x\downarrow0$ for $m=0,1,2$, the derivative of order $m$ of the $k$th summand on the right is $O(2^{-8k}\xi^{8-m})$ near zero, uniformly in $k$. Hence
    \begin{equation*}
        F(\xi)=1+O(\xi^8),\qquad F'(\xi)=O(\xi^7),\qquad F''(\xi)=O(\xi^6)\qquad(\xi\downarrow0),
    \end{equation*}
    and $\wh\chi$ is twice continuously differentiable across the origin.

    For large $\xi$, the $k=0$ term bounds $F(\xi)$ from below by a constant times $\xi^{10}\e^{-2\xi}$. The formula for $h$ and the derivative bounds on $S^{-1/2}$ also imply $|(h^2)^{(m)}(\xi)|\lesssim \xi^{10}\e^{-2\xi}$ for $\xi\geq1$ and $m=0,1,2$. By termwise differentiation,
    \begin{equation*}
        |F^{(m)}(\xi)|\lesssim \xi^{10}\e^{-2\xi}\sum_{k=0}^\infty 2^{k(10+m)}\e^{-2(2^k-1)\xi}\lesssim \xi^{10}\e^{-2\xi}\qquad(\xi\geq1).
    \end{equation*}
    It follows that $(F^{1/2})^{(m)}(\xi)=O(\xi^5\e^{-\xi})$ at infinity for $m=0,1,2$. In particular, $\wh\chi,\wh\chi''\in L^1(\R)$ and $\wh\chi\in L^2(\R)$. The inverse Fourier transform $\chi$ is real and even, and two integrations by parts yield
    \[|\chi(t)|\lesssim(1+|t|)^{-2}\qquad(t\in\R).\]
    Thus $\chi\in L^1(\R)$ and, by Plancherel, $\chi\in L^2(\R)$. The definitions of $F$ and $\wh\chi$ verify the second identity in \eqref{eq:LP}, so $(\psi,\chi)$ is tight.
\end{proof}

\subsection{Admissible systems}\label{subsec:proofs-admissible}

We finally prove \cref{thm:main} and \cref{cor:mallat-setting}, relying on the construction carried out in Appendix~\ref{app:construction}.

\begin{proof}[Proof of \cref{thm:main}]
    Let $h$ and $F$ be as in \cref{prop:zero-free}, with $F(0)\coloneqq1$, and define
    \begin{equation*}
        \wh\psi\coloneqq h\one_{(0,\infty)},\qquad \wh\chi(\xi)\coloneqq F(|\xi|)^{1/2}\quad(\xi\in\R).
    \end{equation*}
    By \cref{prop:zero-free,lem:zero-free-regularity} we have $\psi,\chi\in L^1(\R)\cap L^2(\R)$, and $(\psi,\chi)$ is tight with real positive profile $h$ and $\wh\chi(0)=1$. The wavelet $\psi$ is analytic by construction, and $\chi$ is real and even since $\wh\chi$ is real and even. The same results establish (ii), including twice continuous differentiability and decay of the derivatives up to order two as $O((1+|t|)^{-3})$, as required in \cite[Section 2]{Mallat2012}; in particular, the bound $|\psi(t)|\lesssim(1+|t|)^{-5}$ ensures the finite second moment.

    The nonnegative Gaussian $\rho$ from \cref{lem:rational-admissible,prop:admissible-modified} satisfies
    \begin{equation*}
        \wh\rho(0)=1,\qquad |\wh\rho(\xi)|\leq|\wh\chi(2\xi)|\quad(\xi\in\R),\qquad \inf_{1\leq\xi\leq2}\alpha(\xi)>0,
    \end{equation*}
    which proves (iii); hence the norm-preservation assertion in (i) follows from \cite[Theorem 2.6]{Mallat2012}, and it also follows from \cref{prop:getter-admissibility}. Finally, positivity of $h$ ensures Mallat's nondegeneracy condition (N), while (ii) verifies (M) and (R), so (iv) follows from \cref{thm:bruna-iff}(ii), \cref{rem:amplification-spaces} and \cref{lem:root-value}.
\end{proof}

The extension to Mallat's setting is a direct consequence of \cref{thm:universal}.

\begin{proof}[Proof of \cref{cor:mallat-setting}]
    The decay bounds and continuity of $\psi,\psi',\psi''$ give $\psi\in W^{2,1}(\R)$, and \textnormal{(M)} holds because $\int_\R(1+t^2)(1+|t|)^{-3-\delta}\dd t<\infty$, hence \cref{thm:universal} applies. The pair of \cref{thm:main} satisfies $\psi^{(j)}(t)=O((1+|t|)^{-5-j})$ by \cref{lem:zero-free-regularity}, which gives the case $\delta=2$.
\end{proof}

\section{Further directions and examples}
\label{sec:further}

\Cref{cor:mallat-setting} applies in particular to Mallat's own example, the analytic cubic spline Battle-Lemari\'e wavelet, for which he reported a numerical check of (A) in his normalization \cite[Section 2.3]{Mallat2012}. In Mallat's frequency variable $\omega$, formula (59) of \cite{Mallat1989} expresses its profile, up to a translation that does not affect normalized coefficients, as $H(\omega/2+\pi)\wh\varphi(\omega/2)$, where $H$ is the smooth, nonnegative, $2\pi$-periodic filter of formula (58), bounded together with all its derivatives, and $\wh\varphi$ is the Fourier transform of the Battle-Lemari\'e scaling function, whose derivatives decay as $O(|\omega|^{-4})$ by formulas (56)--(57). The centered profile is therefore real and nonnegative, satisfies (N), vanishes to order four at the origin, and decays together with its derivatives as $O(\xi^{-4})$, so that, for each $j\in\{0,1,2\}$, integrating by parts $5+j$ times in the inverse Fourier integral for $\psi^{(j)}$ gives $\psi^{(j)}(t)=O((1+|t|)^{-5-j})$. The boundary terms at zero vanish up to derivative order $3+j$, since $\xi^jh(\xi)$ vanishes to order $4+j$ at zero. Moreover, formula (58) yields $|H(\omega)|^2+|H(\omega+\pi)|^2=1$, which implies $|\wh\varphi(2\omega)|^2+|\wh\psi(2\omega)|^2=|\wh\varphi(\omega)|^2$ for $\omega>0$ before normalization, and telescoping with $\wh\varphi(0)=1$ shows that the analytic wavelet, normalized by the factor $\sqrt2$ required in \eqref{eq:LP}, forms a tight pair with the low-pass filter $\chi(t)=2\varphi(2t)$. For a path $p=(\lambda_1,\ldots,\lambda_m)$, replacing $\psi$ by $cT_b\psi$ with $c\neq0$ multiplies the propagated responses to $f$ and $\delta$ by $|c|^m$ and translates both by $b\sum_{j=1}^m\lambda_j^{-1}$. Their normalized coefficients therefore agree for the two choices of wavelet. Thus the original centering and scalar normalization also yield discontinuity at the empty path along finite paths for a dense $G_\delta$ set of real inputs.

Two questions about this example remain open. By \cref{prop:zero-set-asymptotic}, condition (R) amounts to the absence of simple real zeros, which would make the coefficients generically unbounded, and preliminary numerical experiments suggest that there are none; a rigorous verification of (A) would place this failure within the hypotheses of Mallat's conjecture. We also do not know whether the rotation in Appendix~\ref{app:construction} is needed for generic unboundedness, that is, whether the wavelet with the profile $h_0$ in \eqref{eq:rational-profile} itself has simple real zeros.

Our analysis of discontinuity along finite paths concerns paths of length two. At higher depth the envelope entering the last wavelet is itself a cascade of convolutions and moduli whose zeros and corners would have to be controlled. In higher dimensions, the singularities of the modulus also depend on the geometry of the zero set. Near a zero of a $C^2$ function $F$ where $DF$ has real rank two, the Hessian of $|F|$ is of order $|y|^{-1}$ in the transverse variable $y=(\Rea F,\Ima F)$ and hence locally integrable, whereas rank-one zeros can produce codimension-one corners, as for $F(x_1,x_2)=x_1+\iu x_1^2$. Extending the dichotomy therefore requires an analysis of normalizers and numerators adapted to this geometry.

It remains open in the present analysis whether convergence at the empty path holds along sequences of finite paths of unbounded length with uniformly bounded frequency rise.

By \cref{thm:universal}, every tight pair as in that theorem whose wavelet has a simple real zero exhibits bounded depth-two coefficients that, for generic inputs, fail to converge to $|\int_\R f|$ along suitable paths approaching the empty path. The pair of \cref{prop:tight-zero} realizes this behavior with a simple zero at the origin. Condition (A) for that particular pair remains to be checked.

\appendix

\section{Construction of a tight pair with an admissible zero-free wavelet}\label{app:construction}

The pair of \cref{thm:main} is obtained in two steps. We first construct an explicit tight pair and verify Mallat's admissibility condition for it; we then remove possible real zeros of its wavelet by a small rotation of the profile, preserving both tightness and admissibility.

\subsection{The initial pair}

In the spirit of the classical construction of dyadic Littlewood--Paley decompositions from differences of dilates of a single function \cite{Grafakos2014}, we build the profile from the decreasing function $E(\xi)\coloneqq(1+\xi^8)^{-1}$, $\xi\geq0$, and set $\beta\coloneqq\sqrt{2(1-2^{-8})}$. Define $h_0$ on $[0,\infty)$ and $\wh{\chi_0}$ on $\R$ by
\begin{equation}\label{eq:rational-profile}
    h_0(\xi)\coloneqq\sqrt{2\big(E(\xi/2)-E(\xi)\big)}=\frac{\beta\,\xi^4}{\sqrt{(1+\xi^8)(1+2^{-8}\xi^8)}},\qquad \wh{\chi_0}(\xi)\coloneqq E(|\xi|/2)^{1/2},
\end{equation}
together with $\wh{\psi_0}\coloneqq h_0\one_{(0,\infty)}$. Since $h_0^2=2(E(\cdot/2)-E)$, both sums in \eqref{eq:LP} telescope, proving that $(\psi_0,\chi_0)$ is tight. The next lemma collects the analytic properties of the initial pair, in particular the asymptotics of $\psi_0$ that confine its possible real zeros to a compact set.

\begin{lemma}\label{lem:rational-pair}
    The profile $h_0$ is positive on $(0,\infty)$, and
    \begin{equation}\label{eq:rational-near-zero}
        h_0(\xi)=\beta\,\xi^4g(\xi^8)
    \end{equation}
    for every $\xi\geq0$ sufficiently close to zero, where $g$ is analytic near zero and $g(0)=1$. The profile $h_0$ extends holomorphically to the sector $\{z\neq0:|\arg z|<\pi/8\}$, and $h_0^{(k)}(\xi)=O_k(\xi^{-4-k})$ as $\xi\to\infty$ for every $k\geq0$. The wavelet $\psi_0$ is twice continuously differentiable on $\R$ and real analytic on $\R\setminus\{0\}$. Moreover, $\psi_0(0)>0$ and, as $|t|\to\infty$,
    \begin{equation}\label{eq:rational-tail}
        \psi_0(t)=\gamma t^{-5}+O(|t|^{-6}),\qquad \psi_0^{(j)}(t)=O(|t|^{-5-j})\quad(j\in\{1,2\}),\qquad \gamma\coloneqq-\frac{24\beta}{(2\pi\iu)^5}\neq0.
    \end{equation}
    The function $\wh{\chi_0}$ is real, even and smooth, and $\wh{\chi_0}^{(k)}(\xi)=O_k(|\xi|^{-4-k})$ as $|\xi|\to\infty$ for every $k\geq0$. The low-pass filter $\chi_0\in L^1(\R)\cap L^2(\R)$ is twice continuously differentiable, with derivatives of order at most two decaying faster than any power.
\end{lemma}

\begin{proof}
    The identity \eqref{eq:rational-near-zero} holds with $g(w)=(1+w)^{-1/2}(1+2^{-8}w)^{-1/2}$. Since $z^8$ avoids $(-\infty,0]$ for $z$ in the sector, the principal branches of the two factors in $g(z^8)$ define a holomorphic extension of $h_0$, with $|h_0(z)|\lesssim|z|^{-4}$ for large $|z|$ in every closed subsector. Cauchy's estimates on discs of radius proportional to $\xi$ therefore yield the bounds for $h_0^{(k)}$.

    Since $\xi^jh_0(\xi)$ is integrable on $(0,\infty)$ for $j\in\{0,1,2\}$, Fourier inversion yields $\psi_0\in C^2(\R)$ and $\psi_0(0)=\int_0^\infty h_0(\xi)\dd\xi>0$. Fix $0<\theta<\pi/8$ and, for $\sigma\in\{-1,1\}$, define the ray
    \[ \Gamma_\sigma\coloneqq\{r\e^{\iu\sigma\theta}:r>0\}, \]
    oriented away from the origin. Fix $t\in\R\setminus\{0\}$ and $j\in\{0,1,2\}$, and set $\sigma=\sgn(t)$. In the sector between the positive real axis and $\Gamma_\sigma$, the exponential has modulus at most one. The bounds on $h_0$ near zero and at infinity imply that the integrals over the circular arcs of radii $r$ and $R$ are $O(r^{j+5})$ and $O(R^{j-3})$, respectively. Applying Cauchy's theorem and letting $r\downarrow0$ and $R\to\infty$, we obtain
    \begin{equation*}
        \psi_0^{(j)}(t)=\int_{\Gamma_\sigma}(2\pi\iu z)^jh_0(z)\e^{2\pi\iu tz}\dd z.
    \end{equation*}
    The integral defines, for fixed $\sigma$, a holomorphic function on $\{t\in\C:\Ima(t\e^{\iu\sigma\theta})>0\}$, since the exponential decays uniformly along the ray on compact subsets of this half-plane. This proves real analyticity on each real half-line.

    On either ray, \eqref{eq:rational-near-zero} and the decay at infinity imply $|h_0(z)-\beta z^4|\lesssim_\theta |z|^5$. Since the exponential has modulus $\e^{-2\pi|t||z|\sin\theta}$ for real $t$ of sign $\sigma$, replacing $h_0(z)$ by $\beta z^4$ incurs an error of order $|t|^{-6-j}$. The resulting integral is
    \begin{equation*}
        \int_{\Gamma_\sigma}\beta(2\pi\iu z)^jz^4\e^{2\pi\iu tz}\dd z=\frac{\beta(2\pi\iu)^j(4+j)!}{(-2\pi\iu t)^{5+j}},
    \end{equation*}
    which for $j=0$ is the leading term in \eqref{eq:rational-tail} and for $j\in\{1,2\}$ gives the asserted decay.

    Finally, $\wh{\chi_0}(\xi)=(1+(\xi/2)^8)^{-1/2}$ is real, even and smooth, with the stated derivative bounds. In particular, all derivatives of $\xi^j\wh{\chi_0}(\xi)$ are integrable for $j\in\{0,1,2\}$, so Fourier inversion and integration by parts yield the assertions on $\chi_0$.
\end{proof}

\subsection{Admissibility of the initial pair}\label{app:admissibility}

Let $(\psi,\chi)$ be a tight pair with real profile $h$, and let $\rho$, $\eta$ and $\wh\Psi$ be as in (A); we set
\begin{equation*}
    \alpha(\xi)\coloneqq\sum_{j\in\Z}\wh\Psi(2^j\xi)h(2^j\xi)^2\qquad(\xi>0),
\end{equation*}
in terms of which (A) requires $\inf_{1\leq\xi\leq2}\alpha(\xi)>0$, while by \eqref{eq:LP} its constraint on $\rho$ reads $|\wh\rho(\xi)|\leq|\wh\chi(2\xi)|$ for $\xi\neq0$. This is the one-dimensional case of \cite[(2.27)--(2.28)]{Mallat2012}. Indeed, Mallat's frequency variable $\omega$ corresponds to $\xi=\omega/(2\pi)$ in our Fourier convention, and his frequency shift is accordingly $2\pi\eta$. For an analytic wavelet, only the positive argument contributes to the sum over the two orientations, so either sign of $\omega$ leads to the same sum. Since $\alpha(2\xi)=\alpha(\xi)$, its infimum over any octave equals the one over $[1,2]$. For the initial pair, condition (A) can be verified with an explicit Gaussian $\rho$: the shift $\eta=3/2$ centers the comparison on the octave $[1,2]$, while the Gaussian exponent $4/5$ ensures the low-pass comparison and permits explicit estimates for the admissibility sum.

\begin{lemma}\label{lem:rational-admissible}
    Let $\rho(x)\coloneqq\sqrt{5\pi/4}\,\e^{-5\pi^2x^2/4}$, so that $\wh\rho(\xi)=\e^{-4\xi^2/5}$, and let $\eta\coloneqq3/2$. Then $\wh\rho(\xi)\leq\wh{\chi_0}(2\xi)$ for all $\xi\in\R$, with strict inequality for $\xi\neq0$. For this choice of $\rho$ and $\eta$, the function $\alpha_0$ associated with $(\psi_0,\chi_0)$ satisfies
    \[ \inf_{\xi>0}\alpha_0(\xi)>0. \]
\end{lemma}

\begin{proof}
    The function $s\mapsto s^3\e^{-8s/5}$ attains its maximum on $[0,\infty)$ at $s=15/8$, so
    \[ 4s^3\e^{-8s/5}\leq4\big(15/(8\e)\big)^3<8/5\qquad(s\geq0). \]
    Multiplying by $\e^{8s/5}$ and integrating over $[0,\xi^2]$ yields $1+\xi^8<\e^{8\xi^2/5}$ for $\xi\neq0$; therefore, for every $\xi\in\R$,
    \[ \wh\rho(\xi)^2=\e^{-8\xi^2/5}\leq(1+\xi^8)^{-1}=\wh{\chi_0}(2\xi)^2, \]
    with equality only at $\xi=0$, which proves the comparison after taking square roots.

    Fix $\xi>0$ and set $x_j\coloneqq2^j\xi$. By tightness, $\sum_{j\in\Z}h_0(x_j)^2=2$. We first estimate
    \[ V(\xi)\coloneqq\sum_{j\in\Z}h_0(x_j)^2(x_j-\eta)^2. \]
    Since $(x-\eta)^2=1/4+(x-1)(x-2)$, the constant term contributes $1/2$ to $V(\xi)$, while the second term is nonpositive on $[1,2]$. On the two tails we set $u=x$ if $0<x<1$ and $u=2/x$ for $x>2$; in the first case $h_0(x)^2\leq2(1-E(x))$, and in the second $h_0(x)^2\leq2E(x/2)$; in both cases we have $h_0(x)^2\leq2u^8$. The factor $(x-1)(x-2)$ equals $(1-u)(2-u)$ on the lower tail and $2u^{-2}(1-u)(2-u)$ on the upper tail. Since $u(2-u)\leq1$, the corresponding summands are bounded by $2u^5(1-u)$ and $4u^5(1-u)$, respectively.

    On each tail, the values of $u$ are $2^{-k}u_0$ for $k\in\Nzero$, where $u_0\in(0,1]$ is the largest value on that tail. For $0\leq v\leq1$ we have
    \begin{equation*}
        v^5(1-v)\leq\frac13v^3(1-v^3)\leq\frac1{12},\qquad v^5(1-v)\leq\frac14v^4.
    \end{equation*}
    Using the first bound at $k=0$ and the second for $k\geq1$, we obtain
    \begin{equation*}
        \sum_{k=0}^{\infty}(2^{-k}u_0)^5(1-2^{-k}u_0)\leq\frac1{12}+\frac14\sum_{k=1}^{\infty}2^{-4k}=\frac1{10}.
    \end{equation*}
    The two tails therefore contribute at most $2/10$ and $4/10$ respectively, so $V(\xi)\leq11/10$ for every $\xi>0$.

    By the definition of $\wh\Psi$ in (A), the inequality $1-\e^{-s}\leq s$ for $s\geq0$ and the identity $\sum_{k=1}^{\infty}k4^{-k}=4/9$ imply
    \[ \wh\Psi(\eta+t)\geq\e^{-8t^2/5}-\frac{32}{45}t^2. \]
    The same estimate on $1-\e^{-s}$ yields $|\wh\Psi(\eta+t)|\leq1+32t^2/45$, so tightness and the bound on $V(\xi)$ ensure absolute convergence of the series for $\alpha_0(\xi)$. Applying Jensen's inequality to the exponential term with probability weights $h_0(x_j)^2/2$ and using $V(\xi)\leq11/10$, we conclude that
    \begin{equation*}
        \frac{\alpha_0(\xi)}2\geq\e^{-4V(\xi)/5}-\frac{16}{45}V(\xi)\geq\e^{-9/10}-\frac25>0
    \end{equation*}
    uniformly in $\xi>0$.
\end{proof}

\subsection{Removal of real zeros and persistence of admissibility}

\begin{figure}[htbp]
    \centering
    \includegraphics{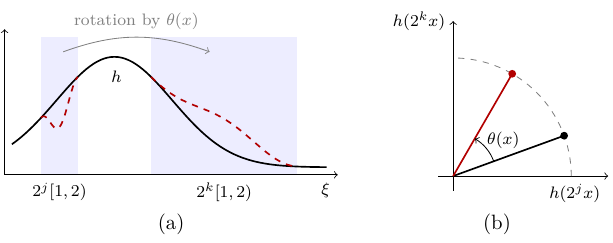}
    \caption{Profile rotations that preserve tightness, illustrated in the setting of \cref{prop:zero-free}. (a) The initial profile $h_0$ and an illustrative rotated profile (dashed), which differs from $h_0$ only on $[1/2,1)$ and $[1,2)$; a positive rotation transfers squared profile mass from the first interval to the second. (b) For each $x\in[1,2)$, the pair $(h(x/2),h(x))$ is rotated through $\theta(x)$, preserving the sum of squares.}
    \label{fig:rotation}
\end{figure}

We preserve the first identity in \eqref{eq:LP} by rotating the values of the profile at two adjacent octaves (see \cref{fig:rotation}). More precisely, let $h$ be real and satisfy that identity, and let $\theta\in C_c^\infty((1,2))$ be real, extended by zero to $\R$. Define $\widetilde h$ by
\begin{equation*}
    \begin{aligned}
        \widetilde h(x/2)&=h(x/2)\cos\theta(x)-h(x)\sin\theta(x),\\
        \widetilde h(x)&=h(x/2)\sin\theta(x)+h(x)\cos\theta(x),
    \end{aligned}
\end{equation*}
for $1\leq x<2$, leaving $h$ unchanged outside $[1/2,2)$. The two squared values have the same sum before and after the rotation, and $\widetilde h$ therefore satisfies the same identity. A related construction in \cite[Definition 2.1 and Theorem 2.4]{WardUnser2014} uses isometric Fourier multipliers to preserve Parseval tightness.

Applied to the initial profile through a sufficiently small angle, such a rotation removes all real zeros of $\psi_0$, if there are any, while preserving the positivity of the profile.

\begin{proposition}\label{prop:zero-free}
    There exists a real profile $h>0$ on $(0,\infty)$ such that $h-h_0\in C_c^\infty((1/2,2))$ and
    \[ \frac12\sum_{j\in\Z}h(2^{-j}\xi)^2=1\qquad(\xi>0). \]
    The wavelet $\psi$ defined by $\wh\psi=h\one_{(0,\infty)}$ has no real zeros. Moreover, there is a function $\Delta\in C_c^\infty((1,2))$, extended by zero outside $(1,2)$, such that $\Delta\geq0$ and, for every $\xi>0$,
    \begin{equation*}
        h(\xi)^2-h_0(\xi)^2=\Delta(\xi)-\Delta(2\xi),\qquad F(\xi)\coloneqq\frac12\sum_{j=-\infty}^{0}h(2^{-j}\xi)^2=E(\xi/2)+\frac12\Delta(\xi).
    \end{equation*}
    If $\psi_0$ has real zeros, $h$ can be obtained by rotating $(h_0(x/2),h_0(x))$ through $a\varphi(x)$ for $1<x<2$, with a fixed nonnegative $\varphi\in C_c^\infty((1,2))$ and any sufficiently small $a>0$.
\end{proposition}

\begin{proof}
    By \cref{lem:rational-pair}, the wavelet $\psi_0$ is real analytic on $\R\setminus\{0\}$. Since $\psi_0(0)>0$, continuity excludes zeros near the origin, while \eqref{eq:rational-tail} excludes them for sufficiently large $|t|$. Its real zeros are therefore finite in number and have finite order. If there are none, the assertions hold with $h=h_0$ and $\Delta=0$. If there are real zeros, denote them by $t_1,\ldots,t_q$. Near each $t_j$ there exist an integer $r_j\geq1$ and a function $B_j$, analytic near $t_j$, such that, for real $t$ near $t_j$,
    \[ \psi_0(t)=(t-t_j)^{r_j}B_j(t),\qquad B_j(t_j)\neq0. \]

    For a real $\varphi\in C_c^\infty((1,2))$ to be chosen below and $a\in\R$, rotate $(h_0(x/2),h_0(x))$ through $a\varphi(x)$ for $1<x<2$, that is, apply the rotation described above with $\theta=a\varphi$. Denote the resulting profile and wavelet by $h_a$ and $\psi_a$, respectively. Writing $P_\varphi\coloneqq\partial_a\psi_a|_{a=0}$, differentiation of the rotation formulas, together with the substitution $\xi=x/2$ in the lower octave, yields
    \begin{equation*}
        P_\varphi(t)=\int_1^2\varphi(x)K_t(x)\dd x,\qquad K_t(x)\coloneqq h_0(x/2)\e^{2\pi\iu tx}-\frac12h_0(x)\e^{\pi\iu tx}.
    \end{equation*}
    Each of the functions $x\mapsto\Ima(K_{t_j}(x)/B_j(t_j))$, $1\leq j\leq q$, is real analytic on $(0,\infty)$; if it vanished identically on $(1,2)$, it would vanish on all of $(0,\infty)$, so $K_{t_j}(x)$ would then lie in the line $B_j(t_j)\R$ for every $x>0$. At $x=1/|t_j|$ we have $K_{t_j}(x)=h_0(x/2)+\frac12h_0(x)>0$, forcing the line to be $\R$. At $x=1/(2|t_j|)$, however, $\Ima K_{t_j}(x)=-\frac12\sgn(t_j)h_0(x)\neq0$. Each of the finitely many real analytic functions therefore has isolated zeros, and there is consequently an open subinterval of $(1,2)$ on which all of them have constant nonzero sign. Any nonnegative, nonzero $\varphi\in C_c^\infty((1,2))$ supported in this subinterval satisfies
    \[ \Ima\big(P_\varphi(t_j)/B_j(t_j)\big)\neq0\qquad(1\leq j\leq q). \]

    We then choose for each $j$ a bounded open interval $I_j$ about $t_j$ on whose closure both $|B_j|$ and $|\Ima(P_\varphi/B_j)|$ are bounded away from zero. The second derivative in $a$ of the profile perturbation is supported on a fixed compact set and uniformly bounded for $a$ near zero. By Fourier inversion, $\partial_a^2\psi_a$ is consequently bounded uniformly in $t$ for these $a$. Since $\psi_0(t)/B_j(t)=(t-t_j)^{r_j}$ is real on $I_j$, Taylor's formula in $a$ yields
    \begin{equation*}
        \Ima\left(\frac{\psi_a(t)}{B_j(t)}\right)=a\left(\Ima\left(\frac{P_\varphi(t)}{B_j(t)}\right)+O(a)\right),
    \end{equation*}
    uniformly for $t\in I_j$. There are only finitely many intervals, so the lower bounds on $|\Ima(P_\varphi/B_j)|$ exclude zeros of $\psi_a$ in their union for all sufficiently small $a>0$. On their complement, $(1+|t|)^5|\psi_0(t)|$ is bounded away from zero, by \eqref{eq:rational-tail} for large $|t|$ and by compactness elsewhere. Since $h_a-h_0$ has fixed compact support in $(1/2,2)$ and each of its derivatives is $O(|a|)$, every Schwartz seminorm of $\psi_a-\psi_0$ is $O(|a|)$ as well. As a result, the wavelet $\psi_a$ has no real zeros and $h_a$ stays positive on both modified intervals for all sufficiently small $a>0$.

    Set $h=h_a$ for any such $a$; as the angle increases from $0$ to $a\varphi(x)$, the derivative of the upper component with respect to the angle is the lower component, which remains positive. The upper component therefore increases along the rotation, leading to $h(x)\geq h_0(x)$ for $1<x<2$. Consider then $\Delta\coloneqq(h^2-h_0^2)|_{(1,2)}$, extended by zero to $\R$, satisfying $\Delta\in C_c^\infty((1,2))$ and $\Delta\geq0$. Since the rotation preserves the sum of the two squares, we have
    \[ h(\xi)^2-h_0(\xi)^2=\Delta(\xi)-\Delta(2\xi)\qquad(\xi>0), \]
    and summing over $2^k\xi$, $k\geq0$, yields the claimed formula for $F$.
\end{proof}

The modified pair inherits the regularity and decay of the initial pair, together with the lower bound on $|\psi|$ that yields \textnormal{(R)}.

\begin{lemma}\label{lem:zero-free-regularity}
    Let $h$, $F$ and $\psi$ be as in \cref{prop:zero-free}, and let $\wh\chi(\xi)\coloneqq F(|\xi|)^{1/2}$, with $F(0)\coloneqq1$. Then $\psi\in C^2(\R)\cap W^{2,1}(\R)$, $|\psi|\in W^{2,1}(\R)$, and
    \begin{equation*}
        |\psi^{(j)}(t)|\lesssim(1+|t|)^{-5-j}\quad(j\in\{0,1,2\}),\qquad |\psi(t)|\gtrsim(1+|t|)^{-5}\qquad(t\in\R).
    \end{equation*}
    The multiplier $\wh\chi$ is real and even with $\wh\chi(0)=1$, and the pair $(\psi,\chi)$ is tight. The low-pass filter $\chi\in L^1(\R)\cap L^2(\R)$ is twice continuously differentiable, with derivatives of order at most two decaying faster than any power.
\end{lemma}

\begin{proof}
    Since $h-h_0$ is smooth with compact support in $(0,\infty)$, the difference $\psi-\psi_0$ is a Schwartz function, and the asymptotics in \eqref{eq:rational-tail} then hold for $\psi$. They yield the upper bounds and, since $\gamma\neq0$, the lower bound for large $|t|$, which extends to all $t$ by the positive minimum of $|\psi|$ on compact intervals. In particular, $\psi\in W^{2,1}(\R)$ has no real zeros, so that $|\psi|\in W^{2,1}(\R)$ by \cref{lem:complex-modulus-BV}. Since $F$ is smooth and positive and coincides with $E(\cdot/2)$ outside $[1,2]$, the difference $\wh\chi-\wh{\chi_0}$ is smooth with compact support, and $\chi-\chi_0$ is a Schwartz function. The assertions on $\chi$ thus follow from \cref{lem:rational-pair}, and tightness holds by the definition of $F$ and \cref{prop:zero-free}.
\end{proof}

Finally, the rotation only increases the admissibility sum, therefore condition (A) persists for the modified pair.

\begin{proposition}\label{prop:admissible-modified}
    Let $\rho$ and $\eta$ be as in \cref{lem:rational-admissible}. For the pair $(\psi,\chi)$ constructed in \cref{prop:zero-free,lem:zero-free-regularity}, we have $\wh\rho(\xi)\leq\wh\chi(2\xi)$ for all $\xi\in\R$ and $\alpha(\xi)\geq\alpha_0(\xi)$ for all $\xi>0$. In particular, $\psi$ satisfies (A).
\end{proposition}

\begin{proof}
    Since $F(r)\geq E(r/2)$ for $r\geq0$, the low-pass comparison follows from \cref{lem:rational-admissible}. For the Gaussian $\rho$, the definition in (A) shows that $\wh\Psi(\eta+t)$ decreases with $|t|$. Fix $\xi>0$ and let $u$ be the unique element of $\{2^j\xi:j\in\Z\}\cap[1,2)$. With $\Delta$ as in \cref{prop:zero-free}, the series for $\alpha(\xi)$ differs from the absolutely convergent series for $\alpha_0(\xi)$ only at the frequencies $u/2$ and $u$, so
    \begin{equation*}
        \alpha(\xi)-\alpha_0(\xi)=\Delta(u)\bigl(\wh\Psi(u)-\wh\Psi(u/2)\bigr).
    \end{equation*}
    Since $\eta=3/2$, we have
    \[ (u/2-\eta)^2-(u-\eta)^2=3u(2-u)/4\geq0. \]
    By the aforementioned monotonicity of $\wh\Psi(\eta+t)$, this gives $\wh\Psi(u)\geq\wh\Psi(u/2)$, therefore $\alpha(\xi)\geq\alpha_0(\xi)$ and \cref{lem:rational-admissible} yields $\inf_{\xi>0}\alpha(\xi)>0$.
\end{proof}

\section*{Statements and declarations}

\noindent\textbf{Funding.} This work was supported by the Deutsche Forschungsgemeinschaft (DFG, German Research Foundation)---project number 442047500/SFB 1481 Sparsity and Singular Structures.

\noindent\textbf{Competing interests.} On behalf of all authors, the corresponding author states that there is no conflict of interest.

\noindent\textbf{Data availability.} No datasets were generated or analyzed during this research.

\noindent\textbf{Use of AI tools.} We benefited from exchanges with large language models (ChatGPT and Claude), guided by our own ideas and discussions; some suggestions from the models opened up directions that we developed further. We used these tools to explore alternative strategies, test parameter choices, check calculations and arguments, trace prior work in the literature, and assist with drafting text and figures. We verified and reworked all incorporated material, and take full responsibility for the manuscript.

\bibliographystyle{plainurl}
\bibliography{refs}

\end{document}